\documentclass[reqno,12pt]{amsart}
\usepackage[margin=1in,marginparwidth=75pt,centering]{geometry}
\usepackage{mathtools,mathrsfs,lineno,paralist,graphicx,float}
\usepackage{xcolor}

\usepackage{amssymb,amsthm,amsmath}
\usepackage[T1]{fontenc}
\usepackage[utf8]{inputenc}
\usepackage{color}
\usepackage[svgnames]{xcolor}
\usepackage{ifpdf}
\usepackage{multirow}
\usepackage{makecell}

\ifpdf \usepackage[pdftex,pdfstartview=FitH,pdfpagemode=none,colorlinks,bookmarks,linkcolor=blue,
citecolor=Indigo
]{hyperref} \else  \usepackage[hypertex]{hyperref} \fi

\usepackage[nobysame,abbrev,alphabetic]{amsrefs}

\usepackage{pgfplots}
\usepackage{tikz}
\usetikzlibrary{arrows}
\usepackage{comment}
\usepackage{bm}
\DeclareSymbolFont{boldaccents}{OT1}{cmr}{bx}{n}
\DeclareMathAccent{\dot}{\mathalpha}{boldaccents}{"5F}
\usepackage[normalem]{ulem}
\usepackage{enumerate}
\usepackage{enumitem}

\usepackage[mathcal]{eucal}

\newcommand{\red}[1]{{\textcolor{red}{#1}}}

\definecolor{fadeblue}{RGB}{0,57,128}
\def\fadeblue{\color{fadeblue}}
\usepackage{etoolbox}
\patchcmd{\section}{\normalfont}{\normalfont \fadeblue}{}{}
\patchcmd{\subsection}{\normalfont}{\normalfont \fadeblue}{}{}
\patchcmd{\subsubsection}{\normalfont}{\normalfont \fadeblue}{}{}

\usepackage{calc}
\renewcommand{\leq}{\leqslant}
\renewcommand{\geq}{\geqslant}
\newcommand{\hide}[1]{}

\newcommand\op[1]{\operatorname{#1}}

\newcommand\Item[1][]{%
  \ifx\relax#1\relax  \item \else \item[#1] \fi
  \abovedisplayskip=0pt
  \abovedisplayshortskip=0pt~
  \vspace*{
  -8pt
  }
  }
\newcommand\IItem[1][]{%
  \ifx\relax#1\relax  \item \else \item[#1] \fi
  \abovedisplayskip=0pt
  \abovedisplayshortskip=0pt~
  \vspace*{
  -\baselineskip
  }
  }

\date{}

\author{Svetlana Jitomirskaya}
\address{Department of Mathematics, University of California, Berkeley, CA 94720, USA} 
 \email{sjitomi@berkeley.edu}

\author{Xianzhe Li}
\address{Department of Mathematics, University of California, Berkeley, CA 94720, USA} 
 \email{xianzhe@berkeley.edu}

\author{Liyang Shao}
\address{Department of Mathematics, University of California, Berkeley, CA 94720, USA} 
 \email{liyang\_shao@berkeley.edu}

\theoremstyle{definition}
\newtheorem{theorem}{Theorem}[section]
\newtheorem{corollary}{Corollary}[section]

\newtheorem{lemma}{Lemma}[section]

\newtheorem{remark}{Remark}[section]

\newtheorem{example}{Example}[section]

\numberwithin{equation}{section}

\newcommand{\mc}[1]{\mathcal{#1}}

\newcommand{\N}{{\mathbb N}}
\newcommand{\Q}{{\mathbb Q}}

\newcommand{\R}{{\mathbb R}}
\newcommand{\C}{\mathbb{C}}
\newcommand{\T}{{\mathbb T}}

\newcommand{\Z}{{\mathbb Z}}
\newcommand{\ii}{{i}}


\makeatletter
\def\saveenum{\xdef\@savedenum{\the\c@enumi\relax}}
\def\resetenum{\global\c@enumi\@savedenum}
\makeatother

\newcommand{\tr}{\mathrm{tr}}

\newcommand{\SL}{\mathrm{SL}}
\DeclarePairedDelimiter{\abs}{\lvert}{\rvert}

\usetikzlibrary{patterns}

\newcommand{\I}{\mathbf{I}}
\newcommand{\K}{\mathbf{K}}
\newcommand{\B}{\mathbf{B}}

\newcommand{\TT}{\mathbb{T}}
\newcommand{\PP}{{\mathbb P}}

\begin{document}

\date{}
\pagestyle{plain}
\title{Continuity of the Intersection Spectrum}

\maketitle
\begin{abstract}
We prove that for one-frequency analytic Schr\"odinger operators, the intersection spectrum  is continuous  in the Fr\'echet--Nikodym metric, i.e., $|S_-(\alpha_n)\,\Delta\,S_-(\alpha)| \to 0$ whenever $\alpha_n \to \alpha \in \mathbb{R}.$ In particular, $|S_-(\alpha)|$ is continuous on $\mathbb{R}$, and for every rational $\alpha$ there exists a sequence of rationals $\frac{p_n}{q_n}\to\alpha$ such that $S_-(\frac{p_n}{q_n})\to S_-(\alpha)$ set-theoretically up to null sets, answering a question of Jitomirskaya and Marx \cite{JM2012} and establishing the rational-frequency counterpart to Last's intersection spectrum conjecture.
\end{abstract}

\section{Introduction}\label{sec: intro}
Let $v\in C^\omega(\mathbb T,\mathbb R)$. We consider  one-frequency Schr\"odinger operator on $\ell^2(\mathbb{Z})$:
\begin{equation}\label{original form}
 (H_{\alpha,x}u)_n = u_{n+1} + u_{n-1} + v(x + n\alpha) u_n.
\end{equation}
For irrational $\alpha$, the spectrum is independent of phase $x.$ For rational $\alpha=\frac{p}{q}$, the operator is periodic for each fixed phase, but the spectrum generally depends on $x.$ This leads to the notions of union and intersection spectrum, introduced in \cite{AS1983,AMS1990}:
\[
 S_+(\tfrac{p}{q})=\bigcup_{x\in\mathbb T}\sigma(H_{p/q,x}),
 \qquad
 S_-(\tfrac{p}{q})=\bigcap_{x\in\mathbb T}\sigma(H_{p/q,x})=\bigcap_{x\in\mathbb T}\sigma_{\mathrm{ac}}(H_{p/q,x}).
\]
In other words, $S_+(\tfrac{p}{q})$ consists of the energies that belong to the spectrum for some phase, and $S_-(\tfrac{p}{q})$ consists of those belonging to the spectrum for every phase. $S_\pm$ can be defined for irrational $\alpha$ as well, and, by minimality, $S_+(\alpha)=\sigma(H_{\alpha,x})$ and $S_-(\alpha)=\sigma_{\mathrm{ac}}(H_{\alpha,x})$.

$S_+(\alpha)$ is continuous in Hausdorff topology \cite{Elliott82,AS1983}, but $S_-(\alpha)$ is obviously not (see Example~\ref{coutex-top}). Our main result establishes continuity of $S_-(\alpha)$ in the Fr\'echet--Nikodym metric on Borel sets:
\[
 d(A,B)=|A\,\Delta\,B|,
\]
where $|\cdot|$ is the Lebesgue measure.

\begin{theorem}\label{thm-FNm}
For any $v\in C^\omega(\mathbb T,\mathbb R)$, the map $\alpha\mapsto S_-(\alpha)$ is continuous on $\mathbb{R}$ in the Fr\'echet--Nikodym metric; that is,
\[
 d\bigl(S_-(\alpha_n),S_-(\alpha)\bigr)=\bigl|S_-(\alpha_n)\,\Delta\,S_-(\alpha)\bigr|\to 0
 \qquad\text{whenever }\alpha_n\to\alpha\text{ in }\mathbb{R}.
\]
\end{theorem}

It of course immediately implies
\begin{corollary}
The map $\alpha\mapsto |S_-(\alpha)|$ is continuous on $\mathbb{R}$.
\end{corollary}

Last's intersection spectrum conjecture states that for irrational $\alpha,$ $S_-(\alpha)$ can be recovered as the set-theoretic limit\footnote{See Section~\ref{limit definition} for the precise definition.} of $S_-(\tfrac{p_n}{q_n})$ along some sequence $\tfrac{p_n}{q_n}\to\alpha$. For irrational frequencies, this was established by Jitomirskaya and Marx \cite[Theorem~1.1]{JM2012}. Passing to a subsequence in Theorem~\ref{thm-FNm} gives the same statement for all frequencies, answering, in particular, the corresponding question for rational $\alpha$ in \cite{JM2012}:

\begin{corollary}\label{Cor:set-}
For any $\alpha\in\mathbb{R}$ there is a sequence $\tfrac{p_n}{q_n}\to\alpha$ such that
\[
 \lim_{n\to+\infty} S_-(\tfrac{p_n}{q_n})=S_-(\alpha).
\]
\end{corollary}

\begin{remark}
Passing to a subsequence in Corollary~\ref{Cor:set-} is necessary: even for the subcritical almost Mathieu operator ($v(x)=\cos(2\pi x)$), for any $\alpha$ with $|S_-(\alpha)|>0$ there is a sequence $\frac{p_n}{q_n}\to\alpha$ with $\liminf_{n\to\infty} S_-(\frac{p_n}{q_n})=\emptyset$ (Example~\ref{coutex-ae contininuity}). In particular, this disproves the stronger formulation of the intersection spectrum conjecture given in \cite{Shamis_2011}, even for the almost Mathieu operator. Together with the failure of Hausdorff continuity (Example~\ref{coutex-top}), this shows that continuity in the Fr\'echet--Nikodym metric is the strongest form of continuity one can expect along arbitrary sequences. 
\end{remark}

\begin{remark}\label{coutex-union}
By the openness of uniform hyperbolicity, the inclusion $\limsup_{n\to+\infty} S_+(\alpha_n)\subseteq S_+(\alpha)$ holds in general\footnote{Indeed, this inclusion holds set-wise, not just a.e., for any continuous $v$ and any sequence $\alpha_n\to\alpha\in\R$.}. However, for small $v$ and rational $\alpha=\frac{p}{q}$, by combining Corollary~\ref{Cor:set-} with subcriticality, one can construct counterexamples where $S_+(\frac{p_n}{q_n})$ converges to $S_-(\frac{p}{q})\subsetneq S_+(\frac{p}{q})$.
\end{remark}

The rational $\alpha$ case is significantly more subtle than that of irrational $\alpha$ for such approximation questions. It is not only that powerful irrational $\alpha$ tools such as reducibility and global theory are not available, but the minimal quality of approximation of $\alpha$ by other rationals is missing.

Indeed, the better approximants $\alpha$ has the easier it is for objects to converge along such approximants. Every irrational $\alpha$ has a canonical sequence of approximants $\tfrac{p_n}{q_n}$ with $|\alpha-\tfrac{p_n}{q_n}|<Cq_n^{-2},$ a property crucially used in \cite{JM2012}. However, if $\frac{a}{b}\neq\tfrac{p}{q}$, then
\begin{equation}\label{eq:1/bq}
 \left|\frac ab-\frac pq\right|
 =\frac{|aq-pb|}{bq}
 \ge \frac1{bq}.
\end{equation}
Thus rational frequencies are the worst of all reals in the quality of approximation by distinct rationals, with a power-law gap in the quality between rationals and even the worst approximated irrationals. Despite this seemingly unsurmountable arithmetic obstruction, Theorem~\ref{thm-FNm} shows that the intersection spectrum at $\tfrac{p}{q}$ can still be recovered from large-period rational intersection spectra, and in fact along arbitrary approximating sequences.

\subsection{Ideas of the proof}
The proof of Theorem~\ref{thm-FNm} splits into the forward inclusion $|S_-(\alpha)\setminus S_-(\alpha_n)|\to 0$ and the backward inclusion $|S_-(\alpha_n)\setminus S_-(\alpha)|\to 0$. By density of $\mathbb{Q}$ in $\mathbb{R}$, a standard diagonal argument (see the end of Section~\ref{backward inclusion}) reduces both inclusions to rational sequences $\frac{p_n}{q_n}\to\alpha$.

The previous approach at irrational frequencies hinges on the continuity of the Lyapunov exponent \cite{Shamis_2011,JM2012}, which is not extendable to rational frequencies (Example~\ref{coutex-LE}). In addition, the forward inclusion in \cite{JM2012} uses continued-fraction approximants and does not cover arbitrary sequences $\frac{p_n}{q_n}\to\alpha$. For a rational frequency $\alpha=\frac{p}{q}$, by Floquet--Bloch theory the spectrum is characterized by the trace of the monodromy. The starting (and crucial) point of our analysis is the monodromy identity \eqref{monodromy-q_n}:
\[
 \bigl[M_{q_n}^E(\tfrac{p_n}{q_n},x)\bigr]^q
 =M_{qq_n}^E(\tfrac{p_n}{q_n},x)
 =\prod_{j=0}^{q_n-1} M_q^E\bigl(\tfrac{p_n}{q_n},x+j\delta_n\bigr),
 \qquad \delta_n=\frac{r_n}{q_n}=q\Bigl(\frac{p_n}{q_n}-\frac{p}{q}\Bigr),
\]
where $r_n=qp_n-pq_n$, and $M_k^E(\beta,x)$ is the $k$-step transfer matrix defined in Section~\ref{prelim}. In particular, $E\in S_-(\frac{p_n}{q_n})$ if and only if $|\tr M_{q_n}^E(\frac{p_n}{q_n},x)|\le 2$ (equivalently, $|\tr [M_{q_n}^E(\frac{p_n}{q_n},x)]^q|\le 2$) for every $x\in\mathbb{T}$.

For the forward inclusion at $\alpha=\frac{p}{q}$, away from the boundary of $S_-(\tfrac{p}{q})$ the $q$-periodic monodromy $M_q^E(\tfrac{p}{q},x)$ is {\it uniformly elliptic} for every phase.\footnote{Possibly meeting $\pm I$.} After a quantitative conjugacy to rotations, the $q$-th power of the $q_n$-periodic monodromy becomes a long product of blocks close to rotations, with the phase shifted by $\delta_n$ at each step. Using monotonicity of the rotation phase and a Kuzmin--Landau type bound for the associated oscillatory sums, we prove an adiabatic cancellation estimate showing that the non-rotational components do not accumulate up to a controlled length (Theorem~\ref{estimate thm}). Under the slow-drift condition $|r_n|^3/q_n\to 0$, this control persists across all $q_n$ steps and keeps the trace of this product uniformly close to $2\cos\phi_{n,q_n}(x)$, so the forward inclusion can be proved directly from the trace (Appendix~\ref{sec:slow-drift}). Without a slow-drift restriction, however, uniform control of the trace over $q_n$ steps fails even for the almost Mathieu operator: in Example~\ref{ex}, there is an energy in the interior of $S_-(\tfrac{p}{q})$ for which the approximating cocycle is weakly hyperbolic and the traces of the $q_n$-periodic monodromies diverge in absolute value uniformly in phase.

To go beyond slow drift (and also treat arbitrary sequences at irrational frequencies), we work instead with the projective action \cite{AYZ2023Dry,LXZ2026Monotonicity} and the fibered rotation number. Pointwise hyperbolicity cannot be avoided, but for convergence in measure it is enough to establish rotations reducibility on a set of nearly full measure. For this purpose we use the perturbative reducibility results of \cite{AFK2011,HY2012,YZ2013}.

In the irrational case (Section~\ref{sec:irrational-reducibility}), Kotani theory and \cite{AFK2011} allow us to conjugate $(\alpha,M^E)$ close to constant rotations, with the conjugacies uniformly bounded in $C^0$, on a compact subset $K\subset S_-(\alpha)$ of large measure. For a nearby irrational frequency, we fix the conjugacy to rotations at an energy with Diophantine rotation number. As $E$ varies, monotonicity of Schr\"odinger cocycles \cite{Avila2009LP} and the formula for the derivative of the projective action imply a uniform lower bound on how fast the rotation number changes near this energy. Thus we only need to exclude a small set of energies. By compactness of the analytic conjugacies, we obtain rotations reducibility at the rational approximants.

When $\alpha=\frac{p}{q}$ is rational (Sections~\ref{sec:perturbed-rotations}--\ref{forward inclusion}), Kotani theory and global reducibility are no longer available. Instead, we stop the adiabatic cancellation estimate (Theorem~\ref{estimate thm}) at the scale $m_n=\lceil\delta_n^{-1}\rceil$, where the error stays $O(\sqrt{\delta_n})=o(1)$ with no slow-drift assumption. Translation by $1$ and the cocycle over the $\delta_n$-shift form a commuting pair. By normalizing the latter as in \cite{Pan23}, we obtain a $1$-periodic analytic cocycle $(\beta_n,C_t)$ that is $O(\sqrt{\delta_n})$-close to constant rotations $R_t$ and inherits uniform symplectic monotonicity (Lemma~\ref{lem:pair-normalization}). We then use the same parameter-exclusion and compactness argument as in the irrational case to complete the forward inclusion.

{For the backward} inclusion (Section~\ref{backward inclusion}){, the case of} irrational $\alpha$ follows directly from \cite{Shamis_2011}. For rational $\alpha=\frac{p}{q}$, if an energy lies outside $S_-(\tfrac{p}{q})$, there is a phase for which it lies in a gap of the limiting rational operator. On compact subsets of such gaps, the $q$-periodic monodromy is hyperbolic. Here one works on shorter scales, where the phase drift is negligible, so that this hyperbolicity persists for the nearby rational dynamics. Combining local persistence of expansion with monotonicity of Schr\"odinger cocycles (via {the} projective action), we obtain exponentially small bounds on the overlap of approximating bands with fixed compact subsets of gaps.

It remains to handle the fact that bounded gaps may move and close as the phase varies. We do this by separating energies near gap-closing points from energies lying in gaps of definite size. The former set has small total measure, while the latter can be covered by finitely many compact gap regions to which the hyperbolic estimate applies.


\subsection{Historical context and comparison}
In experiments and numerics, the study of irrational $\alpha$ is usually approached through their rational approximations \cite{hofstadter1976}, so the corresponding convergence problems become natural and important.
The question in \cite{JM2012} about approximating spectra of operators with rational frequencies was motivated, of course, by the almost Mathieu operator (that is, $v=2\lambda \cos 2\pi (\cdot)$), in many ways the simplest case. One of the Aubry--Andr\'e conjectures \cite{AA} popularized in Barry Simon's lists \cite{Simon1984,Simon2000} was that for $|\lambda|\leq 1$, $|S_+(\alpha)|=4|1-|\lambda||$ at any irrational frequency. This conjecture was resolved through a combination of \cite{AMS1990,Last93,Last94,JK02,AK06} (see also \cite{JK19} for a simpler all-frequency argument). Its proof was closely related to the identity $|S_-(\alpha)|=4|1-|\lambda||$ valid at \emph{any} frequency; thus, the measure of $S_-$ is not only convergent upon rational approximation but intrinsically independent of the frequency.

Empirically, rational approximation properties consistently hold for various spectral and dynamical quantities at irrational frequencies $\alpha$. Surprisingly, however, this approximation behavior can fail when the target frequency is rational, as exemplified by the Lyapunov exponent (see Example~\ref{coutex-LE} or cf.\ \cite{Avila2015}) and the union spectrum $S_+$ (see Remark~\ref{coutex-union} or cf.\ \cite{AMS1990}).

Motivated by the constancy in the almost Mathieu case, it was a natural expectation that, despite the failure of approximation properties for other objects at rationals, measure or (along subsequences) set-theoretic convergence of $S_-$ should still hold at rational $\alpha$ as well.
Recently, Gorodetski and Kleptsyn \cite{GK26} obtained this result for the almost Mathieu operator for $0<\lambda<1$. They proved that the moments of the restricted Lebesgue measure $\mathrm{Leb}|_{S_-(\alpha)}$ are polynomials in $\lambda$ whose coefficients are trigonometric polynomials in $\alpha$. Their proof extends the operator-theoretic argument of \cite{AMS1990}, relying on phase-locking of the band edges of $S_-(\frac{p}{q})$ and an even--odd alternation structure specific to the almost Mathieu operator. In particular, $\mathrm{Leb}|_{S_-(\alpha)}$ depends continuously on $(\alpha,\lambda)$ in the weak-$\ast$ topology (which, for indicator functions, is equivalent to Fr\'echet--Nikodym continuity of $S_-(\alpha)$).  Moreover, it is shown in \cite{GK26} that $\mathrm{Leb}|_{S_-(\alpha)}$ depends  even smoothly ($C^\infty$ on $\alpha$ and analytically on $\lambda$ when integrated against analytic test functions). Whether such higher regularity extends beyond the almost Mathieu operator to general analytic potentials remains open, and we expect genuine obstructions.

We note that the approach of \cite{GK26} seems to not extend beyond the cosine potential. Our argument is entirely different, even in the almost Mathieu case.

The analytic category emerged as a natural class for various (conjectured) universalities for operators \eqref{original form} since the work of Bourgain and collaborators \cite{bbook}. Its special significance for approximation questions became clear after a very delicate $C^\omega$ continuity of the Lyapunov exponent at $\alpha \notin \Q$ result of \cite{BJconti} met a surprising $C^\infty$ discontinuity example by Wang--You \cite{WY2013}; a sharp transition was later identified within Gevrey classes \cite{GWYZ21,LTY}.
In the present paper, analyticity enters essentially through the analytic normal form, the finiteness of gap-closing and critical points (Lemma~\ref{lem:simple roots}), the complex-strip monodromy and normalization estimates, and analytic rotations reducibility.

For rational approximation properties of $S_\pm$ outside the analytic regime at irrational frequencies, we refer to \cite{JMavi14,ZhaoETDS,ZhaoNon}; for the convergence of rational approximations of logarithmic capacity, harmonic, and equilibrium measures at irrationals, see \cite{HJ24,HJ25}.

\subsection*{Acknowledgements} This work was supported by NSF DMS-2052899, DMS-2155211, and Simons 
896624. XL was also supported by an AMS-Simons Travel Grant. SJ would like to thank A. Gorodetski and V. Kleptsyn for discussions in April 2025 that inspired her renewed interest in this question. XL would like to thank Y. Pan for useful discussions. XL was also grateful to UC Irvine for its hospitality; part of this work was completed during a visit there. 

\subsection*{AI Statement}
The version of Theorem~\ref{thm-FNm} under the slow-drift condition (Appendix~\ref{sec:slow-drift}) was completed without the use of AI and presented at a UCB seminar and two conferences in April-July 2026. During a recent revision, we constructed Example~\ref{ex} showing the failure of pointwise trace bounds without slow drift, prompting a complete shift from the trace-based forward argument to the projective-action framework of \cite{AYZ2023Dry} already used in Section~\ref{backward inclusion}. 
 Once this direction looked promising, the authors discussed the idea with an LLM, which pointed to the rotations reducibility part of \cite{AFK2011} (a work we were familiar with, but had previously used here only for its product perturbation lemma). We then realized that positive-measure rotations reducibility suffices despite unavoidable pointwise hyperbolicity, giving the unconditional proof in Sections~\ref{sec:irrational-reducibility} and~\ref{forward inclusion}. Astra 6.2 was also used for checking technical steps and editing.

\section{Preliminaries\label{prelim}}
Unless otherwise noted, we use $\|\cdot\|$ to denote the spectral norm for matrices, and $(a,b)=\gcd(a,b)$ to denote the greatest common divisor of integers $a$ and $b$.
For $h>0$, let $\T_h=\{z\in\C/\Z:|\Im z|<h\}$. We write
$F\in C_h^\omega(\T,X)$ if $F:\T\to X$ admits a bounded holomorphic
extension to $\T_h$. We use the notation
\[
 \|F\|_h=\sup_{z\in\T_h}\|F(z)\|,\qquad
 \|F\|_0=\sup_{x\in\T}\|F(x)\|,\qquad
 \widehat F_0=\int_\T F(x)\,dx.
\]
Let us denote 
\(J=\begin{pmatrix}
    0& -1\\ 1& 0
\end{pmatrix}\), \( R_{\rho} = \left(\begin{matrix} \cos 2\pi \rho & -\sin 2\pi \rho \\ \sin 2\pi \rho & \cos 2\pi \rho \end{matrix}\right)=\exp(2\pi\rho J).\label{rotation}
\) Note $M^*JM=J$ for any $M\in\mathrm{SL}(2,\R)$. 
We denote the product of matrices in the following way: $$\prod_{j=0}^{k-1}W_j=W_{k-1}W_{k-2}\cdots W_0.$$

\subsection{Notions of convergence}\label{limit definition}
Let $\mathcal B$ denote the Borel subsets of $\mathbb R$ modulo Lebesgue-null sets; all set limits below are understood in this sense.
For $B_n,B\in\mathcal B$, we say that $B_n$ converges set-theoretically
to $B$, and write $\lim_{n\to\infty}B_n=B$ in $\mathcal B$, if
\begin{equation}
 \liminf_{n\to\infty}B_n=\limsup_{n\to\infty}B_n=B.
\end{equation}
Here, as usual,

\[
\liminf_{n \to \infty} B_n := \bigcup_{n \in \mathbb{N}} \bigcap_{k \ge n} B_k , \qquad
\limsup_{n \to \infty} B_n := \bigcap_{n \in \mathbb{N}} \bigcup_{k \ge n} B_k .
\]
Equivalently, 
\[
\lim_{n\to\infty} \chi_{B_n} = \chi_B \quad \text{Lebesgue a.e.},
\]
where \( \chi_A \) denotes the indicator function of the set \( A \).
We say that $B_n$ converges to $B$ in the Fr\'echet--Nikodym metric if
\[
 d(B_n,B)=\|\chi_{B_n}-\chi_B\|_{L^1}=|B_n\,\Delta\,B|\to0.
\]
For sets in a common bounded interval, set-theoretic convergence in $\mathcal B$
implies Fr\'echet--Nikodym convergence by dominated convergence.
Conversely,
Fr\'echet--Nikodym convergence gives set-theoretic convergence
along a subsequence.

\subsection{Lie algebra isomorphism}\label{Lie-isomorphism}
The Cayley element 
\[
\mc{C}=\frac{1}{\sqrt{2\ii }}\begin{pmatrix}
    1&- \ii \\1& \ii 
    \end{pmatrix}
\]
induces an isomorphism from $ \mathrm{sl}(2,\R) $ to $ \mathrm{su}(1,1)$, which is given by $B\mapsto \dot{B}:= \mc{C}B\mc{C}^{-1}$.  
    More precisely, a direct computation leads to
    \begin{equation}\label{isom}
    \mc{C}\begin{pmatrix}
        x&y+z\\y-z&-x
        \end{pmatrix}\mc{C}^{-1}=\begin{pmatrix}
        \ii z&x-\ii y\\x+\ii y&-\ii z
        \end{pmatrix}.
    \end{equation}
In particular, \begin{equation}
    \dot J=\begin{pmatrix}
        -i&0\\0&i
    \end{pmatrix},\ \exp(\alpha\dot J)=\begin{pmatrix}
        \exp(-i\alpha)&0\\0&\exp(i\alpha)\label{cayley-rotation}
    \end{pmatrix}.
\end{equation}

\subsection{Projective action, rotation number}\label{sec:projective-action}
We briefly list some necessary
facts from \cite{AYZ2023Dry}.
Identify  $\R\PP^1$ with $\R/\Z$ by the map 
$ \Lambda_\theta = \begin{bmatrix} \cos \pi \theta \\ \sin \pi \theta \end{bmatrix} \mapsto \theta $. 
A \textit{frame} $v_\theta$ of a given $\Lambda_\theta $ is any non-zero scalar multiple of this spanning vector. Given
$A \in \mathrm{SL}(2,\R)$, we denote by $\theta \mapsto A \cdot \theta$
the projective action $\R/\Z \to \R/\Z$.  Then we can write $A \cdot
\theta=\theta+\phi(\theta)$ for some analytic function $\phi\equiv\phi[A]:\R/\Z \to \R$.
Note that
$\phi$ is not uniquely defined, but two different choices differ by an
integer.  Moreover we have
\begin{equation}
    \label {phi}
\max_{\theta \in \R/\Z} \phi(\theta)-\min_{\theta \in \R/\Z} \phi(\theta)<1.
\end{equation} 

For $\beta\in\R\setminus\Q$ and $A\in C^0(\T,\SL(2,\R))$ homotopic to the identity,
choose $\phi[A(x)]$ continuously in $x$.
With $(\beta,A)^j=(j\beta,A_j)$, the projective rotation number is given by
\[
 \rho(\beta,A)=\lim_{n\to\infty}\frac{1}{n}\sum_{j=0}^{n-1}
 \phi[A(x+j\beta)]\bigl(A_j(x)\Lambda_\theta\bigr)\pmod{\Z},
\]
which is independent of $x$ and $\Lambda_\theta$.

\begin{remark}\label{rem:rotation-continuity}
From the definition, $\rho(q\beta,A_q)=q\rho(\beta,A)\bmod\Z$ for every
integer $q\ge1$. The rotation number is continuous in $(\beta,A)$ at
irrational $\beta$ with respect to the $C^0$ topology on $A$.
For $B\in C^0(\T,\SL(2,\R))$, write
$\deg B=k$ if $B$ is homotopic to $x\mapsto R_{kx}$. Then
\begin{equation}\label{eq:rotation-conjugacy}
 \rho\bigl(\beta,B(\cdot+\beta)^{-1}AB\bigr)
 =\rho(\beta,A)-2\beta\deg B\pmod{\Z}.
\end{equation}
\end{remark}

In general, it is impossible to make a consistent choice of $\phi$ over all $A\in\mathrm{SL}(2,\R)$ without discontinuities. However, such a choice is possible for a continuous one-parameter family: given any $A(t)\in C^0(\mathrm{I},\mathrm{SL}(2,\R))$ on an interval $\mathrm{I}\subset\R$, it is always homotopic to the identity in the sense that there exists a homotopy \(\{A^s(t)\}_{s\in[0,1]}\subset C^0(\mathrm{I},\mathrm{SL}(2,\R))\) with \(A^0(t)=\mathrm{id}\) and
\(A^1(t)=A(t)\). Consequently, one may make a choice of 
$\phi^t(\Lambda_\theta)\equiv\phi[A(t)](\Lambda_\theta)
$
depending continuously on \(t\in \mathrm{I}\). For a more general discussion, see \cite{LW2025Rotation,LXZ2026Monotonicity}.

If further $A(t)\in C^1(\mathrm{I},\mathrm{SL}(2,\R))$, then $\phi^t$ is $C^1$. Note $\partial_t \phi^t$ is independent of the choice of $\phi^t$. We have the following precise formula.

\begin{lemma}[{\cite[Lemma 5.7]{LXZ2026Monotonicity}}]\label{lem:LXZ}
      For every $\Lambda_\theta\in\R\PP^1$, let $v_\theta$ be a frame of this line. Then
      \[
         \partial_t \phi [A(t)](\Lambda_\theta)=-\frac{1}{\pi} \frac{v_\theta^* A(t)^* J\,\partial_t A(t)\, v_\theta}{\|A(t) v_\theta\|^2}.
      \]
\end{lemma}

For the Schr\"odinger cocycle
\[
M^E(x) = \begin{pmatrix} E-v(x) & -1 \\ 1 & 0 \end{pmatrix},
\]
$\rho(\beta,M^E)$ admits a nonincreasing lift in $[0,1]$, and $M^E$ is premonotonic: \[
\inf_{x\in\T}[(M^E)^* J \partial_E M^E](x) =\begin{pmatrix}
    1 & 0\\
    0& 0
\end{pmatrix}\ge 0,\] and its two-step iteration $M^E_2(x)$ is monotonic in the sense of \begin{equation}\label{eq:Schro-mono}
    \inf_{x\in\T}[(M^E_2)^* J \partial_E M^E_2] (x)=\inf_{x\in\T}\begin{pmatrix}
    1+(E-v)^2 & -(E-v)\\
    -(E-v) & 1
\end{pmatrix}(x) > 0.
\end{equation}
\subsection{Monodromy matrix}
For a number $\beta\in\mathbb R,$ define

\[
M_{k}^E(\beta,x):=\prod_{j=0}^{k-1}M^E\Bigl(x+j\beta\Bigr),
\]
where \(M^E\) is the transfer matrix as defined in the previous subsection. 

Then \(M_{q}^E(\frac{p}{q},x)\) is the monodromy matrix at position \(x\) for frequency \(\tfrac{p}{q}\) and energy \(E\).  
\subsection{Periodic Schr\"odinger operators}\label{sec:periodicSO}
For each fixed $x$, let $H_{p/q,x}^q(\kappa)$ denote the $q \times q$ matrix obtained by restricting $H_{p/q,x}$ to a single period $\{1,\dots,q\}$, subject to the Floquet boundary conditions $u_{q+1}=e^{i\kappa}u_1$ and $u_0=e^{-i\kappa}u_q$. The cases $\kappa=0$ and $\kappa=\pi$ correspond to periodic and anti-periodic boundary conditions, respectively. We denote their corresponding eigenvalues by
\[
E_q(0;x) \le \cdots \le E_1(0;x) \quad \text{and} \quad E_q(\pi;x) \le \cdots \le E_1(\pi;x).
\]
{By standard Floquet theory (see, e.g., \cite{Eastham,ReedSimon}), the periodic and anti-periodic eigenvalues interlace:
\[
E_1(0;x)>E_1(\pi;x)\ge E_2(\pi;x)>E_2(0;x)\ge\cdots,
\]
where strict inequalities give the bands and weak inequalities give the (possibly closed) gaps. The bounded gaps of $H_{p/q,x}$ are therefore
\[
G_k(\tfrac{p}{q},x) := 
\begin{cases}
    (E_{k+1}(\pi;x),\, E_k(\pi;x)) & \text{if } k \text{ is odd}, \\
    (E_{k+1}(0;x),\, E_k(0;x)) & \text{if } k \text{ is even},
\end{cases}
\qquad k=1,\dots,q-1,
\]
and the two unbounded gaps are
\[
G_q(\tfrac{p}{q},x) = (-\infty, E_q^*), \qquad G_0(\tfrac{p}{q},x) = (E_1(0;x), \infty),
\]
where $E_q^*=E_q(0;x)$ for $q$ even and $E_q^*=E_q(\pi;x)$ for $q$ odd.

For continuous $v$, the eigenvalues of $H_{p/q,x}^q(\kappa)$ depend continuously on $x\in\mathbb{T}$. In particular, the endpoints of each bounded gap $G_k(\tfrac{p}{q},x)$ form two continuous curves $L_-^k(x)\le L_+^k(x)$ coming from the same boundary condition $\kappa_k\in\{0,\pi\}$.} 

By analyticity and compactness we also have the following.
\begin{lemma}\label{lem:simple roots}
Let $v\in C^\omega(\T,\R)$. For each $1\le k<q$, either
$L_-^k\equiv L_+^k=:L^k\in C^\omega(\T,\R)$, or
$\{x\in\T:L_-^k(x)=L_+^k(x)\}$ is finite.
In the former case, either $L^k$ is constant or
$\{x\in\T:(L^k)'(x)=0\}$ is finite. The finite cardinalities depend only on $v,p,q$.
\end{lemma}




\subsection{Quantitative normal form}
The following lemmas may be known, but as we have been unable to locate them in the literature, we provide brief proofs in Appendix \ref{sec:ApdxA}.
\begin{lemma}\label{lem:normalform-hyper}
    Let $X$ be a compact contractible subset of either $\mathbb{T}^d$ or $\mathbb{R}^d$. Let $A \in C^r(X, \mathrm{SL}(2,\mathbb{R}))$ for $r \in \N\cup\{ \infty, \omega\}$ and $\sigma\in\{1,-1\}$. 
    Suppose $A(x)$ has eigenvalues $ \sigma e^{\pm \lambda(x)}$ with $\lambda(x) > 0$ for all $x \in X$. 
     Then, there exists $B \in C^r(X, \mathrm{SL}(2,\mathbb{R}))$ such that 
    \[
    B^{-1}(x)A(x) B(x) = \sigma\begin{pmatrix}
        e^{\lambda(x)} &  \\
         & e^{-\lambda(x)}
    \end{pmatrix}
    \]
    with estimate $\|B\|_X \leq \sqrt{3} \sup_{x\in X}\sqrt{\frac{\|A(x)\|}{\sinh \lambda(x)}}$. 
\end{lemma}
\begin{remark}
    {Some assumption on $X$ is necessary. The map $A(x) = R_{x/2} \begin{pmatrix} 2 & \\ & 1/2 \end{pmatrix} R_{-x/2}$ is well-defined on $\T$, but admits no continuous diagonalization $B(x)$ on $\T$ because its eigenlines form a M\"obius bundle.}
\end{remark}

\begin{lemma}\label{lem:normalform-elliptic}
    Let $X$ be a compact subset of either $\mathbb{T}^d$ or  $\mathbb{R}^d$. Let $A \in C^r(X, \mathrm{SL}(2,\mathbb{R}))$,  $r\in \N\cup\{\infty,\omega\}$. Suppose $A(x)$ has eigenvalues $e^{\pm 2\pi i \psi(x)}$ with $\psi(x) \in (0,1/2)$ for all $x \in X$. Then, there exists $B \in C^r(X,\mathrm{SL}(2,\mathbb{R}))$  such that $$B^{-1}(x)A(x)B(x) = R_{\pm \psi(x)}$$ 
    with estimate $\|B\|_X \leq \sup_{x\in X}\sqrt{\frac{2\|A(x)\|}{\sin 2\pi\psi(x)}}$.

Moreover, let $\I\subset\R$ be an open interval and let
$A\in C^\omega(\I\times\mathbb T^d,\mathrm{SL}(2,\R))$, $A_t=A(t,\cdot)$,
with $A_t(x)$ elliptic or equal to $\pm I$ and
$A_t^\top J\partial_tA_t>0$ there.
If $A_t:\mathbb T^d\to\mathrm{SL}(2,\R)$ is homotopic to the identity for every
$t\in \I$, then there exist
$B\in C^\omega(\I\times\mathbb T^d,\mathrm{SL}(2,\R))$
and $\psi\in C^\omega(\I\times\mathbb T^d,\R)$ such that
\[
 B_t(x)^{-1}A_t(x)B_t(x)=R_{\psi_t(x)}.
\]
\end{lemma}

\subsection{Perturbations of products of matrices}

In Section~\ref{sec:perturbed-rotations} we will frequently discuss monodromy matrices as products of perturbed rotation matrices. So we will need the following lemmas. The proofs will be presented in Appendix \ref{sec:ApdxA}.

\begin{lemma}[{\cite[Claim 4.6]{AFK2011}, \cite[Lemma 4.3]{ZW2012Reducibility}}] \label{perturbations-of-long-product}
Let \(M_0, M_1, \dots, M_l\) be $\mathrm{SL}(2,\C)$ matrices of compatible dimensions and let \(\Delta_0, \Delta_1, \dots, \Delta_l\) be perturbation matrices such that \(\|\Delta_k\| \le \xi_k\) for some nonnegative numbers \(\xi_k\). Then
\[
M_l (I + \Delta_l) \cdots M_0 (I + \Delta_0) = M^{(l+1)} (I + \Delta^{(l)}),
\]
where \(M^{(k)} = M_{k-1} \cdots M_0\) and \(\Delta^{(l)}\) is a matrix satisfying
\[
\|\Delta^{(l)}\| \le \exp\Biggl( \sum_{k=0}^l \|M^{(k)}\|^2 \xi_k \Biggr) - 1.
\]
\end{lemma}

The next lemma discusses how the perturbation over long products of matrices can be close to the corresponding first order perturbation. The proof will be presented in Appendix \ref{sec:ApdxA}.
\begin{lemma} \label{1storder}
    Let $\omega_1(n) \geq 0$, $\omega_2(n) \geq 0$, and $q(n) \in \mathbb{N}$ satisfy 
    $q(n)\,\omega_1(n)\,\omega_2(n) \to 0$ and $q(n)\,\omega_2(n) \geq 1$ as $n \to +\infty$. 
    Suppose that for a given $1 \leq k \leq q(n)$, the matrices $\{A_{n,j}\}_{j=1}^k$ satisfy
    \begin{equation} \label{eq:cond}
        \left| \sum_{j=l}^m A_{n,j} \right| = O(\omega_1(n)), \quad 1 \leq l \leq m \leq k,\quad (m-l)\omega_2(n)\le1
    \end{equation}
    with $|A_{n,j}| = O(\omega_2(n))$ for all $1 \leq j \leq k$. Then we have
    \[
        \left| \prod_{j=1}^k (I + A_{n,j}) - I - \sum_{j=1}^k A_{n,j} \right| = O(q(n)\,\omega_1(n)\,\omega_2(n)),
    \]
    and $|\prod_{j=1}^k (I + A_{n,j})| = O(1)$.
\end{lemma}

\subsection{Bounds of exponential sum by Kuzmin-Landau} In Section~\ref{sec:perturbed-rotations}, we want to claim that the products of perturbed rotation matrices are still close to a rotation, thus we need the following key Kuzmin-Landau lemma to see the cancellation of components other than rotation matrices. The following lemma, originally from Kuzmin-Landau, essentially says that exponential sums are uniformly bounded when the angle in the summand is monotonic and strictly between $0$ and $\pi.$ The lemma is stated in the form in \cite{Reyna2020}, which was only stated for $\delta_k$ increasing case, while the decreasing case can be easily adapted from the proof presented in \cite{Reyna2020} as in Appendix \ref{sec:ApdxA}.
    \begin{lemma}[Kuzmin]\label{kuzmin}Let $a_1<a_2,...<a_n$ such that $\delta_k=a_{k+1}-a_k\in[\gamma,1-\gamma]$ for some $\gamma\in(0,1/2)$ and $\delta_k$ are monotonic in $k,$ then we have \begin{equation}\left|\sum_{k=1}^n\exp(2\pi ia_k)\right|\leq\frac{1}{\gamma}
    \end{equation}
        
    \end{lemma}

\section{Forward inclusion I: irrational case}\label{sec:irrational-reducibility}

We prove the forward inclusion for irrational $\alpha$, that is,
\[
  |S_-(\alpha)\setminus S_-(\alpha_n)|\to 0
  \qquad\text{as }\alpha_n\to\alpha.
\]
By the diagonal argument at the end of Section~\ref{backward inclusion},
it suffices to consider rational approximants $\alpha_n=p_n/q_n$.

 Recall from Section~\ref{sec: intro} that the key mechanism is as follows: for sufficiently large $n$(thus $\alpha_n$ sufficiently close to $\alpha$), choose a large measure subset $Y_n\subset S_-(\alpha)$ of energies so that for $E\in Y_n,$ $(\alpha_n,M^E)$ is rotations reducible, which in turn implies that $E\in S_-(\alpha_n)$. Such idea of choosing good energies has already been demonstrated by Avila's proof presented in \cite{JM2012} for continuity of $S_-(\alpha)$ along continued fraction approximants of $\alpha,$ except that they instead choose a full measure set of energies $Y\subset S_-(\alpha)$ first for $(\alpha,M^E)$ and then do approximation via IDS.

 To select a set of energies of large measure, we make use of the generalized KAM scheme for quasiperiodic systems [AFK11, HY12, YZ13]. The selection is first made at the level of rotation numbers. One then uses monotonicity of the rotation number in energy  to carry the measure estimates over to the energy axis (see, e.g., \cite{LXZ2026Monotonicity}).

\subsection{Positive measure rotations reducibility}\label{fn:local-setting}

We recall the KAM result we need and obtain uniform bounds on the conjugacies to rotations.

We say that $(\beta,A)$ is {\it analytically rotations reducible} if
there exists $B\in C^\omega(\T,\SL(2,\R))$ such that
$B(x+\beta)^{-1}A(x)B(x)\in\mathrm{SO}(2)$.

Recall that $\phi$ is
Diophantine with respect to $\beta$ if there exist $\kappa^{-1}>1$, $\tau>1$ such that $\phi\in  \mathcal D_\beta(\kappa,\tau)$, where
\begin{equation}\label{fn:dc-set}
 \mathcal D_\beta(\kappa,\tau)=
 \{\phi\in\R:\|\phi-k\beta\|_{\R/\Z}\ge\kappa(1+|k|)^{-\tau},\                    \forall\, k\in\Z\}.
\end{equation}
Write
$\mathcal D_\beta(\kappa)=\mathcal D_\beta(\kappa,2)$.
For every $\beta\in\R$ and $0<\kappa<1$,
\(
 |[0,1]\setminus\mathcal D_\beta(\kappa)|
 \le C\kappa
\).

\begin{lemma}
\label{fn:hy-local}
Let $h>0$, $0<\kappa<1$ and $0<\nu<1/2$. There exist
$h_*=h_*(h)>0$ and $\varepsilon_*=\varepsilon_*(h,\kappa,\nu)>0$
such that, for $\beta\in\R\setminus\Q$,
$\theta\in\T$ and $A\in C_h^\omega(\T,\SL(2,\R))$ satisfying
\[
 \|A-R_\theta\|_h<\varepsilon_*,
 \qquad \rho(\beta,A)\in\mathcal D_\beta(\kappa),
\]
there exist $B\in C^\omega_{h_*}(\T,\SL(2,\R))$ and
$\phi\in C^\omega_{h_*}(\T,\R)$ such that
\[
 B(x+\beta)^{-1}A(x)B(x)=R_{\phi(x)},\qquad \|B-I\|_{h_*}<\nu.
\]
\end{lemma}
\begin{proof}
This is essentially contained in \cite{HY2012,YZ2013}.
\end{proof}

\begin{lemma}\label{fn:conjugacy-compactness}
Let $h,M>0$. Suppose $(\beta_j,A_j)\to(\beta,A)$ in
$\R\times C^0(\T,\SL(2,\R))$ and there exist $B_j\in C_h^\omega(\T,\SL(2,\R))$
conjugating $(\beta_j,A_j)$ to rotations with $\|B_j\|_h\le M$.
Then there exists some $B\in C_h^\omega(\T,\SL(2,\R))$
conjugating $(\beta,A)$ to rotations with $\|B\|_h\le M$.
If $\deg B_j=0$ for all $j$, then $\deg B=0$.
\end{lemma}
\begin{proof}
By Montel's theorem, a subsequence of $B_j$ converges locally uniformly on
$\T_h$ to some $B$ with $\det B=1$ and $\|B\|_h\le M$.
On $\T$, both $B_j(\cdot+\beta_j)\to B(\cdot+\beta)$ and $A_j\to A$
uniformly. Hence $B(x+\beta)^{-1}A(x)B(x)\in\mathrm{SO}(2)$.
As $B^{-1}B_j\to I$ uniformly on $\T$, $B_j$ is homotopic to $B$ for large $j$.
\end{proof}

\begin{lemma}\label{lem:global-to-local}
Let $\alpha\in\R\setminus\Q$. For every $\varepsilon>0$ there are $K\subseteq S_-(\alpha)$ compact and $h,M>0$
with $|S_-(\alpha)\setminus K|<\varepsilon$ such that, for every $E\in K$,
there are $B^E\in C^\omega_h(\T,\SL(2,\R))$ and
$\phi_E\in C^\omega_h(\T,\R)$ satisfying
\begin{equation}\label{fn:uniform-rotation-block}
 B^E(x+\alpha)^{-1}M^E(x)B^E(x)=R_{\phi_E(x)},\qquad
 \deg B^E=0,\qquad \|B^E\|_h\le M.
\end{equation}

For every $0<\kappa<1$, there are $r,h_*,M_*>0$
such that 
$(\beta,M^E)$ admits a degree-zero conjugacy
$B\in C^\omega_{h_*}(\T,\SL(2,\R))$ to rotations, whenever
$\beta\notin\Q$ and
\[
 \|\beta-\alpha\|_{\T}<r,\qquad \operatorname{dist}(E,K)<r,\qquad
 \rho(\beta,M^E)\in\mathcal D_\beta(\kappa).
\]
The conjugacy can be chosen with
 \[\|B\|_{h_*}\le M_*,\qquad \|B\|_0\le 2M .
\]
\end{lemma}
\begin{proof}
By Kotani theory and \cite{AFK2011},
$(\alpha,M^E)$ is analytically conjugate to rotations for a.e.\
$E\in S_-(\alpha)$. We may assume the conjugacy has degree zero, since if $\deg B=k$, replacing $B(x)$ by $B(x)R_{-kx}$ shifts the rotation angle by $k\alpha$ and removes the degree.

For each $j\ge 1$, let $K_j$ be the set of $E\in S_-(\alpha)$ admitting a degree-zero
conjugacy $B^E$ to rotations with $\|B^E\|_{1/j}\le j$.
By Lemma~\ref{fn:conjugacy-compactness}, the sets $K_j$ are closed in the compact set $S_-(\alpha)$, increase with $j$, and exhaust $S_-(\alpha)$ up to a Lebesgue-null set. Choose $j$ large enough that $|S_-(\alpha)\setminus K_j|<\varepsilon$ and $1/j$ lies within the strip of analyticity of $v$. Since $\deg M^E=0$, each rotation angle then admits a periodic analytic lift on $\T_{1/j}$, so \eqref{fn:uniform-rotation-block} holds with $K=K_j$, $M=j$, and any fixed $0<h<1/j$.

Now fix $0<\kappa<1$. Since $\alpha\in\R\setminus\Q$, for each $E_0\in K$ and every $L\ge 1$ we can solve for a real trigonometric polynomial $u$ satisfying
\[
 u(x+\alpha)-u(x)=\sum_{0<|k|\le L}\widehat{\phi_{E_0}}_k e^{2\pi ikx}.
\]
Setting $\widehat B=B^{E_0}R_u$, we have
\[
 \widehat B(x+\alpha)^{-1}M^{E_0}(x)\widehat B(x)
 =R_{\widehat{\phi_{E_0}}_0+\sum_{|k|>L}\widehat{\phi_{E_0}}_k e^{2\pi ikx}},
\]
whose right-hand side converges uniformly on $\T_h$ to the constant rotation $R_{\widehat{\phi_{E_0}}_0}$ as $L\to\infty$. Choose $L$ large enough so that the smallness hypothesis of Lemma~\ref{fn:hy-local} holds with $\nu=1/4$; by continuity, the same bound remains valid for $\widehat B(\cdot+\beta)^{-1}M^E\widehat B$ whenever $(\beta,E)$ is sufficiently close to $(\alpha,E_0)$. Note also that $\deg\widehat B=0$ and $\|\widehat B\|_0=\|B^{E_0}\|_0\le M$, because $R_u$ is a rotation on $\T$. Passing to a finite subcover of $\{\alpha\}\times K$ determines $r>0$, and the resulting conjugacy $B=\widehat B_i P$ (with $\|P-I\|_{h_*}<1/4$) has degree zero and satisfies $\|B\|_{h_*}\le M_*:=\frac54\max_i\|\widehat B_i\|_{h_*}$ and $\|B\|_0\le\frac54M<2M$.
\end{proof}

\subsection{Parameter exclusion}

\begin{lemma}\label{ot:afk-parameter}\label{fn:hy-parameter}
Let $0<\kappa<1$, $\beta\in\R\setminus\Q$, and let $\rho_\beta\colon\mathrm I\to\R$
be continuous and monotone on a compact interval $\mathrm I$. Set
\[
 Y_\beta=\{t\in\mathrm I:\rho_\beta(t)\in\mathcal D_\beta(\kappa)\}.
\]
If $Y_\beta\ne\emptyset$ and
\begin{equation}\label{ot:afk-parameter-smallness}
 |\rho_\beta(t)-\rho_\beta(t_0)|\ge c|t-t_0|
 \qquad(t\in\mathrm I,\ t_0\in Y_\beta)
\end{equation}
for some $c>0$, then
\begin{equation}\label{ot:parameter-image-bound}
 c|\mathrm I\setminus Y_\beta|
 \le |\rho_\beta(\mathrm I)\setminus\mathcal D_\beta(\kappa)|
 \le C\bigl(1+|\rho_\beta(\mathrm I)|\bigr)\kappa.
\end{equation}
\end{lemma}
\begin{proof}
Since $Y_\beta\ne\emptyset$ is closed in $\mathrm I$, every connected component $J$ of $\mathrm I\setminus Y_\beta$ has at least one endpoint in $Y_\beta$. By \eqref{ot:afk-parameter-smallness}, we have $c|J|\le |\rho_\beta(J)|$ on each such component, and summing over $J$ leads to the first inequality in \eqref{ot:parameter-image-bound}. The second inequality follows from periodicity and \eqref{fn:dc-set} on the unit intervals meeting $\rho_\beta(\mathrm I)$.
\end{proof}

\subsection{Forward inclusion for irrationals}

\begin{remark}
Lemma~\ref{fn:hy-local} requires an irrational frequency. Thus, for a given rational
approximant $p/q$, we first select energies at irrational frequencies
$\beta_j\to p/q$. For each energy selected infinitely often, we can
pass to the limit by compactness (Lemma~\ref{fn:conjugacy-compactness}). This extra step is
unnecessary if the approximant itself is irrational.
\end{remark}

\begin{theorem}\label{fn:irrational-theorem}
Let $\alpha\in\R\setminus\Q$ and let $\frac{p_n}{q_n}\to\alpha$ be a sequence of rationals. Then
\[
 \bigl|S_-(\alpha)\setminus S_-(\tfrac{p_n}{q_n})\bigr|\to0.
\]
\end{theorem}

\begin{proof}
Fix $\varepsilon>0$ and take $K,h,M$ as in Lemma~\ref{lem:global-to-local},
so that $|S_-(\alpha)\setminus K|<\varepsilon$; {fixing $K$ fixes the $C^0$ bound $M$, which gives a monotonicity lower bound independent of $\beta$ and $\kappa$.} We may assume $K\ne\emptyset.$
Fix $0<\kappa<1$ and take
$r,h_*,M_*$ from the same lemma for this $\kappa$, with $r<1$.
The intervals $\mathrm I_j=[jr/2,(j+1)r/2]$, $j\in\Z$, that intersect $K$
form a finite cover of $K$, and $\operatorname{dist}(E,K)<r$ on each such $\mathrm I_j$.

For irrational $\beta$ with $\|\beta-\alpha\|_\T<r$, write
$\rho_\beta(E)$ for the nonincreasing continuous lift of $\rho(\beta,M^E)$ in $[0,1]$ and set
\[
 Y_\beta=\rho_\beta^{-1}(\mathcal D_\beta(\kappa)).
\]
Fix $j$ with $\mathrm I_j\cap K\ne\emptyset$ and write $\mathrm I=\mathrm I_j$.
Suppose $E_0\in\mathrm I\cap Y_\beta$ (or, when $\beta=\alpha$, any
$E_0\in\mathrm I\cap K$). By Lemma~\ref{lem:global-to-local},
there is a degree-zero conjugacy $B$ taking $(\beta,M^{E_0})$
to rotations with $\|B\|_0\le2M$. Keeping $B$ fixed as $E$ varies, set
$D^E=B(\cdot+2\beta)^{-1}M_2^E(\beta,\cdot)B$.
By \eqref{eq:Schro-mono}, we have $(D^E)^*J\partial_E D^E\ge C_M^{-1}I$
and $\|D^E\|_0\le C_M$, so Lemma~\ref{lem:LXZ} implies
$\partial_E\phi[D^E(x)](\Lambda_\vartheta)\le-2c_M$ for some $c_M>0$, uniformly in $E,x,\vartheta$.

Choose continuous lifts of the projective actions of $D^E(x)$,
and let $\theta_k^E\in\R$ be the resulting iterates starting
from $\theta_0^E=\theta$, so that $\Lambda_{\theta_k^E}=D^E_k(x)\Lambda_\theta$. For $E>E_0$, since
$D^{E_0}(x+2k\beta)$ is a rotation, following \cite{LXZ2026Monotonicity} we have
\[
 \begin{aligned}
 \phi[D^E(x+2k\beta)](\Lambda_{\theta_k^E})
 &\le \phi[D^{E_0}(x+2k\beta)](\Lambda_{\theta_k^E})-2c_M(E-E_0)\\
 &=\phi[D^{E_0}(x+2k\beta)](\Lambda_{\theta_k^{E_0}})-2c_M(E-E_0).
 \end{aligned}
\]
By Remark~\ref{rem:rotation-continuity}, we may take $E\mapsto 2\rho_\beta(E)$
as a continuous lift of $\rho(2\beta,D^E)$ on $\mathrm I$. Averaging over $0\le k<n$
and letting $n\to\infty$, we find
\[
 2\bigl(\rho_\beta(E)-\rho_\beta(E_0)\bigr)\le-2c_M(E-E_0),
\]
with the opposite inequality for $E<E_0$. Thus
\begin{equation}\label{fn:rotation-comparison}
 |\rho_\beta(E)-\rho_\beta(E_0)|\ge c_M|E-E_0|,\qquad E\in\mathrm I.
\end{equation}

If $\mathrm I\cap Y_\beta\ne\emptyset$, then \eqref{fn:rotation-comparison} applied at every $E_0\in\mathrm I\cap Y_\beta$ verifies \eqref{ot:afk-parameter-smallness} with $c=c_M$, so by Lemma~\ref{ot:afk-parameter},
\[
 c_M|\mathrm I\setminus Y_\beta|
 \le |\rho_\beta(\mathrm I)\setminus\mathcal D_\beta(\kappa)|.
\]
Otherwise, choose any $E_0\in\mathrm I\cap K$. Applying \eqref{fn:rotation-comparison} at $\alpha$ to both endpoints of $\mathrm I$ shows that $|\rho_\alpha(\mathrm I)|\ge c_M|\mathrm I|$. Since there are only finitely many intervals $\mathrm I_j$, continuity of the rotation number at irrational frequencies (Remark~\ref{rem:rotation-continuity}) implies that $|\rho_\beta(\mathrm I)|\ge \frac{c_M}{2}|\mathrm I|$ whenever $\beta$ is sufficiently close to $\alpha$, uniformly in $j$; as $\rho_\beta(\mathrm I)$ is disjoint from $\mathcal D_\beta(\kappa)$, the bound above still holds with $c_M/2$ in place of $c_M$. By monotonicity, the intervals $\rho_\beta(\mathrm I_j)\subset[0,1]$ have pairwise disjoint interiors, so summing over those $\mathrm I_j$ that meet $K$ and using \eqref{fn:dc-set}, we obtain
\[
 |K\setminus Y_\beta|
 \le 2c_M^{-1}|[0,1]\setminus\mathcal D_\beta(\kappa)|\le C_M\kappa.
\]

Now take any rational $p/q$ sufficiently close to $\alpha$ and choose irrationals $\beta_j\to p/q$. Every $E\in K\cap\limsup_j Y_{\beta_j}$ belongs to $Y_{\beta_j}$ for infinitely many $j$, so by Lemma~\ref{lem:global-to-local} there exists for each such $j$ a conjugacy for $(\beta_j,M^E)$ with norm at most $M_*$ on $\T_{h_*}$. By Lemma~\ref{fn:conjugacy-compactness}, $(p/q,M^E)$ is rotations reducible; hence $M_q^E(p/q,x)$ is conjugate to a rotation and $|\tr M_q^E(p/q,x)|\le 2$ for every $x\in\T$. It follows that
\[
 |K\setminus S_-(p/q)|\le\liminf_j|K\setminus Y_{\beta_j}|\le C_M\kappa.
\]
Letting $\kappa\downarrow 0$, we conclude that $\limsup_n|S_-(\alpha)\setminus S_-(p_n/q_n)|\le\varepsilon$.
\end{proof}

\section{Products of perturbed monodromy matrices}\label{sec:perturbed-rotations}

We now turn to the case $\alpha=p/q$. For $E\in\operatorname{int}S_-(p/q)$,
the monodromy matrix $M_q^E(p/q,x)$ is conjugate to a rotation
$R_{\psi_E(x)}$ for each $x$ (see~\eqref{rat:rotation-form}). Since the $q$-step map
fixes the phase, conjugacy preserves the trace at each $x$. If the
trace depends on $x$, we cannot bring the cocycle arbitrarily close
to a constant rotation as we did in the proof of Lemma~\ref{lem:global-to-local}.

Now let $\alpha_n\to\alpha$, with $\alpha_n\ne\alpha$. Each block
of $q$ steps shifts the phase by $q(\alpha_n-\alpha)$ modulo one.
Thus the phase makes one full turn in about $1/(q|\alpha_n-\alpha|)$
blocks, or $1/|\alpha_n-\alpha|$ steps. As we will see in Section~\ref{forward inclusion},
after normalization the product over one such turn is close to a
constant rotation. Its angle is determined by the average over a full
period, which is independent of the initial phase.

We begin by estimating products of the perturbed monodromy matrices
$M_q^E(\alpha_n,\cdot)$. We take $\alpha_n$ rational, although the
estimates up to the first full turn apply equally well to irrational
$\alpha_n$.

Fix $\tfrac{p}{q}\in\Q$ and a rational sequence $\tfrac{p_n}{q_n}\to\tfrac{p}{q}$. Set
\[
 r_n:=qp_n-pq_n,\qquad
 \delta_n:=\frac{r_n}{q_n}=q\Bigl(\frac{p_n}{q_n}-\frac{p}{q}\Bigr)\to0, \qquad m_n:=\lceil|\delta_n|^{-1}\rceil.
\]
Without loss of generality, one can assume $q,q_n\geq 2$ and $r_n>0$ for all $n$ (the other case is trivial or similar).
For simplicity, we denote
\[
 A^E(x):=M_q^E(\tfrac{p}{q},x),\qquad
 A_n^E(x):=M_q^E(\tfrac{p_n}{q_n},x)
\]
for the $q$-step monodromy at $\tfrac{p}{q}$ and its perturbation at $\tfrac{p_n}{q_n}$.\footnote{We will often omit $E$ from the notation.} The central observation
 is the monodromy identity
\begin{equation}\label{monodromy-q_n}
 \bigl[M_{q_n}^E(\tfrac{p_n}{q_n},x)\bigr]^q
 =M_{qq_n}^E(\tfrac{p_n}{q_n},x)
 =\prod_{j=0}^{q_n-1} M_q^E(\tfrac{p_n}{q_n},x+j\delta_n)
 =\prod_{j=0}^{q_n-1} A_n^E(x+j\delta_n).
\end{equation}

{When $E\in\operatorname{int}S_-(\tfrac{p}{q})$, $A^E(x)$ is elliptic or equal to $\pm I$ for every $x\in\T$. Our goal in this section is to show that for $\tfrac{p_n}{q_n}$ close to $\tfrac{p}{q}$, products of $A_n^E$ along the shift $\delta_n$ remain close to rotations.} 

Assume $v\in C^\omega(\T,\R)$. The case of constant $v$ is trivial, so assume $v$ is nonconstant. For every compact interval $\mathrm I\subset\operatorname{int}S_-(\tfrac pq)$, by Lemma~\ref{lem:normalform-elliptic} and \eqref{eq:Schro-mono},
there exist jointly real-analytic $B^E(x)\in\SL(2,\R)$ and
$\psi_E(x)\in\R$ on $\mathrm I\times\T$ such that
\begin{equation}\label{rat:rotation-form}
 B^E(x)^{-1}A^E(x)B^E(x)=R_{\psi_E(x)}.
\end{equation}

In practice, we also exclude from $\operatorname{int}S_-(\tfrac pq)$
the energies $E=L^k(x)$ with $(L^k)'(x)=0$ for the common
boundaries $L_-^k\equiv L_+^k=:L^k$. These form a finite set $E_1,\ldots,E_\ell$ by
Lemma~\ref{lem:simple roots}. 
For the remaining energies,
$\sin(2\pi\psi_E)$ has only finitely many simple zeros, which is used for controlling the accumulation of perturbations.
Indeed, at such a zero the gap closes at $E=L^k(x)$ with
$(L^k)'(x)\ne0$. Differentiating $\psi_{L^k(x)}(x)\in\tfrac12\Z$
and using \eqref{eq:Schro-mono} gives
\[
 \partial_x\psi_E(x)=-(L^k)'(x)\partial_E\psi_E(x)\ne0.
\]
If there were infinitely many, by pigeonhole principle, some common boundary $L^{k}(x)$ will intersect $E$ infinitely many times; therefore by analyticity, $(L^k)(x)\equiv E$, which we have excluded.

Fix a compact interval
$\mathrm I\subset\operatorname{int}S_-(\tfrac pq)\setminus\{E_1,\ldots,E_\ell\}$.
Taylor expansion in the frequency gives
\begin{equation}\label{eq:perturbed-sequence}
 A_n(x)=\bigl(I+\delta_n g(x)+O(\delta_n^2)\bigr)A(x),
\end{equation}
uniformly on a fixed complex neighborhood of $\mathrm I\times\T$, for some
$g\in C^\omega(\mathrm I\times\T,\mathfrak{sl}(2,\R))$.
Tracelessness follows from $\det A_n=\det A=1$.
Set
\begin{equation}\label{eq:hatA-def}
 C_n(x):=B(x+\delta_n)^{-1}A_n(x)B(x),
 \qquad C_n^{(k)}(x):=\prod_{j=0}^{k-1}C_n(x_j),\quad x_j=x+j\delta_n.
\end{equation}
Expanding $B(x+\delta_n)^{-1}$ and using \eqref{rat:rotation-form} and \eqref{eq:perturbed-sequence} gives
\begin{equation}\label{eq:hatA-expansion}
 C_n(x)=\bigl(I+\delta_n h(x)+O(\delta_n^2)\bigr)R_{\psi(x)},
\end{equation}
where
\begin{equation}\label{def-h}
 h(x)=-B(x)^{-1}B'(x)+B(x)^{-1}g(x)B(x).
\end{equation}
Since $\det B=1$ and $\tr g=0$, also $\tr h=0$.

Split
\begin{equation}\label{def-h-components}
 h(x)=h^J(x)+h^K(x)
\end{equation}
such that $\dot{h^J}$ is the diagonal component of $\dot{h}$ and $\dot{h^K}$ is the off-diagonal component, where $\dot{a}$ is defined as \eqref{isom}. Moreover, let $h_J\in C^\omega(\T,\R),h_K\in C^\omega(\T,\C)$ be such that (in particular $h^J=h_J J$)
\begin{equation}\label{def-h-entries}
 \dot{h^J}=\begin{pmatrix}
  -ih_J&0\\0&ih_J
 \end{pmatrix},\qquad
 \dot{h^K}=\begin{pmatrix}
  0&\overline{h_K}\\h_K&0
 \end{pmatrix}.
\end{equation}

Intuitively speaking, $h^J$ corresponds to the rotation components contributing to the long product along the cocycle $A$, while $h^K$ corresponds to non-rotation components. With this in mind, we aim to show that the contribution from $h^K$ is well controlled.

\begin{theorem}\label{estimate thm}\label{rat:product-theorem}
With the notation above, for all sufficiently large $n$,
uniformly in $E\in\mathrm I$, $x\in\T$ and $1\le k\le q_n$,
\begin{equation}\label{main estimate}
 \left\|C_n^{(k)}(x)-\exp(\phi_{n,k}(x)J)\right\|_{\delta_n}
 \le\exp\Bigl(O\bigl((1+k|\delta_n|)\sqrt{|\delta_n|}\bigr)\Bigr)-1,
\end{equation}
where
\begin{equation}\label{def-psi-n}
 \psi_n(x)=2\pi\psi(x)+\delta_n\,h_J(x),
 \qquad
 \phi_{n,k}(x)=\sum_{j=0}^{k-1}\psi_n(x+j\delta_n).
\end{equation}
The implicit constant in the $O$-term depends only on $v,p,q,\mathrm I$.
\end{theorem}

\begin{remark}
The group structure of $\mathrm{SL}(2,\mathbb{R})$ and the conjugacy of $A(x)$ to rotations play crucial roles in this estimate. Without them---or, for example, in the one-dimensional case---the perturbation can turn a rotation into a non-elliptic element.

Another key ingredient is the slow variation of the perturbation in $x$, which means that little randomness is involved.
\end{remark}
\begin{remark}
In particular, when $k=q_n$ and $|r_n|^3/q_n\to0$, the error is $O(\sqrt{|r_n|^3/q_n})=o(1)$, so the monodromy of $A$ along $\tfrac{p_n}{q_n}$ stays close to elliptic for large $q_n$ (see Appendix~\ref{sec:slow-drift}). Away from $\pm I$, its eigenlines also remain almost the same along $A$, giving a discrete version of the adiabatic theorem in the elliptic $\SL(2,\R)$ cocycle case. Without any drift condition, the error is still $O(\sqrt{|\delta_n|})=o(1)$ at $k=m_n$, which is what we use in Section~\ref{forward inclusion}.
\end{remark}
{The proof proceeds by moving all rotation factors to the right and showing that the remaining off-diagonal terms cancel via an exponential sum in the accumulated rotation angle: away from $0$ and $\pi$ this is controlled by Kuzmin--Landau (Lemma~\ref{kuzmin}), while the simple-zero property keeps the number of steps near $0$ and $\pi$ small.}

\subsection*{Proof of Theorem \ref{estimate thm}}

Fix $E_0\in\mathrm I$. If $\psi_{E_0}$ is constant, our choice of $\mathrm I$ implies $\sin(2\pi\psi_{E_0})\ne0$, so $|\sin\psi_n|\ge a>0$
uniformly near $E_0$ for all large $n$. 
Otherwise, at energy $E_0$, let $P(\psi_n)$ count the maximal
monotonicity intervals of $x\mapsto\psi_n(x)$ on $\T$, and set
\[
 Q(\psi_n)=\{x\in\T:\sin\psi_n(x)=0\},\qquad
 s(\psi_n)=\inf_{x\in Q(\psi_n)}|\psi_n'(x)|,
\]
with $s(\psi_n)^{-1}=0$ when $Q(\psi_n)=\emptyset$.
Rouch\'e's theorem and the simple-zero property give uniform bounds
for $P(\psi_n),|Q(\psi_n)|,s(\psi_n)^{-1}$ near $E_0$ for all large $n$.
A compactness argument makes these bounds uniform in $E\in\mathrm I$
for all sufficiently large $n$.

By \eqref{eq:hatA-def},
\[
 A_n^{(k)}(x):=\prod_{j=0}^{k-1}A_n(x_j)
 =M_{kq}^E(\tfrac{p_n}{q_n},x)
 =B(x_k)C_n^{(k)}(x)B(x)^{-1}.
\]
Now we are going to focus on $C_n^{(k)}(x)$.
By \eqref{eq:hatA-expansion} and \eqref{def-h-components},
\begin{equation}\label{reduction to h}
\begin{split}
 C_n^{(k)}(x)
 &=\prod_{j=0}^{k-1}\bigl(I+\delta_nh(x_j)+O(\delta_n^2)\bigr)R_{\psi(x_j)}\\
 &=\prod_{j=0}^{k-1}\bigl[\exp(\delta_nh^K(x_j))\exp(\delta_nh^J(x_j))+O(\delta_n^2)\bigr]R_{\psi(x_j)}
\end{split}
\end{equation}

{We first omit the $O(\delta_n^2)$ terms in \eqref{reduction to h} and estimate the resulting product for $1\le k\le m_n$, then add back the $O(\delta_n^2)$ error, and finally extend to $1\le k\le q_n$ by splitting into blocks of length $m_n$.}

\begin{lemma}\label{estimate lemma}
For all sufficiently large $n$ and every $1\le k\le m_n$, define
\begin{equation}\label{D_k}
\begin{split}
 D_k:=\prod_{j=0}^{k-1}M_j
 &=\prod_{j=0}^{k-1}\exp(\delta_nh^K(x_j))\exp(\psi_n(x_j)J).
\end{split}
\end{equation}
where $M_j=\exp(\delta_nh^K(x_j))\exp(\delta_nh^J(x_j))R_{\psi(x_j)}$. Uniformly in $E\in\mathrm I$,
\[
 \|D_k-\exp(\phi_{n,k}J)\|_{\delta_n}=O\bigl(\sqrt{\delta_n}\bigr).
\]
In particular, $\|D_k\|_{\delta_n}=O(1)$. The constants in the $O$-terms depend
only on $v,p,q,\mathrm I$.
\end{lemma}

\begin{proof}
Fix $x\in\T_{\delta_n}$.
The identity \eqref{D_k} follows from \eqref{def-psi-n},
$h^J=h_J J$, and $R_\rho=\exp(2\pi\rho J)$. Move all rotations $\exp(\psi_n(x_j)J)$ in $D_k$ to the right, namely, iterating conjugation and using the formula $\exp(X)\exp(aY)\exp(-X)=\exp(a\operatorname{Ad}_{\exp(X)}Y)$ ($a\in\R$), we see that
\[
 D_k=\left\{\prod_{j=0}^{k-1}\exp\bigl(\delta_n\operatorname{Ad}_{\exp(\Theta_j J)}h^K(x_j)\bigr)\right\}\exp(\phi_{n,k}(x)J),
\]
where
\begin{equation}\label{def-Theta_j}
 \Theta_j:=\sum_{l=j+1}^{k-1}\psi_n(x_l)\qquad(0\le j\le k-1,\ \Theta_{k-1}:=0),
\end{equation}
so that $\Theta_j-\Theta_{j+1}=\psi_n(x_{j+1})$ for $0\le j\le k-2$. Denoting
\begin{equation}\label{def-C_n,j}
 X_{n,j}:=\delta_n\operatorname{Ad}_{\exp(\Theta_j J)}h^K(x_j),
\end{equation}
we have, by \eqref{def-h-entries} and \eqref{cayley-rotation},
\begin{equation}\label{est-C_{n,j}}
\begin{split}
 \dot{X_{n,j}}
 &=\delta_n\operatorname{Ad}_{\exp(\Theta_j\dot J)}\dot{h^K}(x_j)\\
 &=\delta_n\begin{pmatrix}
  0&\exp(-2i\Theta_j)\overline{h_K(\overline{x_j})}\\
  \exp(2i\Theta_j)h_K(x_j)&0
 \end{pmatrix}.
\end{split}
\end{equation}

Now we aim to prove the following estimate:
\begin{equation}\label{lowdisc}
 \left\|\sum_{j=l}^m X_{n,j}\right\|_{\delta_n}=O\bigl(\sqrt{\delta_n}\bigr),
 \qquad 0\le l\le m\le k-1.
\end{equation}
To prove \eqref{lowdisc}, it suffices, by the boundedness of the Cayley element and \eqref{est-C_{n,j}}, to show
\[
 \left|\sum_{j=l}^m h_K(x_j)\exp(2i\Theta_j)\right|=O\bigl(\delta_n^{-1/2}\bigr).
\]
The upper-right entry is treated similarly.
Abel summation gives
\[
 \begin{aligned}
 \sum_{j=l}^m h_K(x_j)e^{2i\Theta_j(x)}&=h_K(x_{m+1})\sum_{j=l}^m e^{2i\Theta_j(x)}
 -\sum_{j=l}^m\left(\sum_{d=l}^j e^{2i\Theta_d(x)}\right)
 \bigl(h_K(x_{j+1})-h_K(x_j)\bigr)\\
 &=\sum_{d=l}^m
 \underbrace{h_K(x_{m+1})e^{2i(\Theta_d(x)-\Theta_d(\Re x))}}_{O(1)}
 e^{2i\Theta_d(\Re x)}\\
 &\quad-\sum_{j=l}^m
 \underbrace{\bigl(h_K(x_{j+1})-h_K(x_j)\bigr)}_{O(\delta_n)}
 \sum_{d=l}^j
 \underbrace{e^{2i(\Theta_d(x)-\Theta_d(\Re x))}}_{O(1)}
 e^{2i\Theta_d(\Re x)}.
 \end{aligned}
\]
By analyticity and $k\le m_n$, these bounds hold uniformly on $\T_{\delta_n}$.
The two $O(1)$ coefficients have consecutive differences $O(\delta_n)$ in $d$;
the $O(\delta_n)$ factor is independent of $d$.
Applying Abel summation to the first sum and to each inner sum, it remains
to prove the following estimate for real $x\in\T$:
\[
 \left|\sum_{d=l}^j e^{2i\Theta_d}\right|
 =O(\delta_n^{-1/2}),\qquad l\le j\le m.
\]
In a neighborhood where $|\sin\psi_n|\ge a>0$, use
\[
 e^{2i\Theta_d}
 =\frac{e^{2i\Theta_d}-e^{2i\Theta_{d+1}}}
        {1-e^{-2i\psi_n(x_{d+1})}}\qquad(l\le d<j\le m).
\]
By summation by parts and $(j-l)\delta_n<1$, we have
\[
 \left|\sum_{d=l}^j e^{2i\Theta_d}\right|
 \le C\left(a^{-1}
   +a^{-2}\sum_{d=l}^{j-2}
     |\psi_n(x_{d+2})-\psi_n(x_{d+1})|\right)=O(1).
\]
In the remaining neighborhoods, we apply Kuzmin's lemma as follows.
For $l\le j\le m$, we set aside the last term $e^{2i\Theta_j}$. Since the zeros of $\sin\psi_n$ are simple and $(m-l)\delta_n<1$, the set $\mathcal R_n:=\{x\in\T:\operatorname{dist}(\psi_n(x)/\pi,\Z)<\sqrt{\delta_n}\}$ satisfies
\[
 \#\{l\le d<j:x_{d+1}\in\mathcal R_n\}
 =O\!\left(|Q(\psi_n)|
       \left(\frac{1}{s(\psi_n)\sqrt{\delta_n}}+1\right)\right).
\]
Removing these indices and splitting at critical points and integer-band crossings decomposes the remaining indices into $O(P(\psi_n)+|Q(\psi_n)|)$ blocks on which $\psi_n(x_{d+1})/\pi$ is monotone inside $[m_0+\sqrt{\delta_n},m_0+1-\sqrt{\delta_n}]$ for some $m_0\in\Z$. On each block, $a_d:=-\Theta_d/\pi-m_0d$ satisfies $a_{d+1}-a_d=\psi_n(x_{d+1})/\pi-m_0\in[\sqrt{\delta_n},1-\sqrt{\delta_n}]$. Using $e^{-2i\Theta_d}=e^{2\pi ia_d}$ and applying Lemma~\ref{kuzmin} to each block, we obtain
\[
 \left|\sum_{d=l}^j\exp(2i\Theta_d)\right|
 =O\left(\frac{P(\psi_n)+|Q(\psi_n)|}{\sqrt{\delta_n}}+|Q(\psi_n)|\Bigl(\frac{1}{s(\psi_n)\sqrt{\delta_n}}+1\Bigr)\right)=O\bigl(\delta_n^{-1/2}\bigr),
\]
which proves \eqref{lowdisc}.

Now put $A_{n,j}=e^{X_{n,j}}-I$. From \eqref{est-C_{n,j}} and \eqref{lowdisc}, we have
\[
 \|A_{n,j}\|_{\delta_n}=O(\delta_n),\qquad
 \left\|\sum_{j=l}^m A_{n,j}\right\|_{\delta_n}=O(\sqrt{\delta_n}).
\]
Applying Lemma~\ref{1storder} with $q(n)=m_n$, $\omega_1(n)=\sqrt{\delta_n}$, and $\omega_2(n)=\delta_n$, we get
\[
 \prod_{j=0}^{k-1}e^{X_{n,j}}
 =I+\sum_{j=0}^{k-1}X_{n,j}+O(\sqrt{\delta_n})
 =I+O(\sqrt{\delta_n}).
\]
Since $|\Im\phi_{n,k}(x)|=O(1)$, the lemma follows.
\end{proof}

Next we bound $\|C_n^{(k)}-D_k\|_{\delta_n}$ for $1\le k\le m_n$. Set
$\Delta_j=M_j^{-1}(C_n(x_j)-M_j)=O(\delta_n^2)$
by \eqref{reduction to h}. By Lemma~\ref{estimate lemma}, $\|D_j\|_{\delta_n}=O(1)$ for $0\le j\le k$ (with $D_0=I$), so Lemma~\ref{perturbations-of-long-product} implies
\begin{align*}
 \left\|C_n^{(k)}-D_k\right\|_{\delta_n}
 &=\left\|\prod_{j=0}^{k-1}M_j(I+\Delta_j)-\prod_{j=0}^{k-1}M_j\right\|_{\delta_n}\\
 &\le\|D_k\|_{\delta_n}\left(\exp\left(\sum_{j=0}^{k-1}\|D_j\|_{\delta_n}^2\|\Delta_j\|_{\delta_n}\right)-1\right)
 =O(k\delta_n^2)=O(\delta_n).
\end{align*}
Together with Lemma~\ref{estimate lemma}, this shows that
\begin{equation}\label{eq:single-turn-hat}
 \left\|C_n^{(k)}-\exp(\phi_{n,k}J)\right\|_{\delta_n}=O\bigl(\sqrt{\delta_n}\bigr)\qquad (1\le k\le m_n).
\end{equation}

Finally, for $1\le k\le q_n$, we split $C_n^{(k)}(x)$ into
$s=\lceil k/m_n\rceil\le1+k\delta_n$ blocks, all but possibly the last
of length $m_n$. By \eqref{eq:single-turn-hat}, each block has the form $W_a=R_a+E_a$,
where $R_a$ is its comparison rotation and
$\|E_a\|_{\delta_n}=O(\sqrt{\delta_n})$.
By Taylor expansion and periodicity, uniformly on $\T_{\delta_n}$,
\begin{equation}\label{eq:full-block-phase-derivative}
 \begin{aligned}
 \delta_n\partial_x\phi_{n,m_n}(x)=\delta_n\sum_{j=0}^{m_n-1}\psi_n'(x+j\delta_n)
 &=\int_0^{m_n\delta_n}\psi_n'(x+t)\,dt+O(m_n\delta_n^2)\\
 &=\psi_n(x+m_n\delta_n)-\psi_n(x)+O(m_n\delta_n^2)
 =O(\delta_n).
 \end{aligned}
\end{equation}
From the mean value estimate we have $|\Im\phi_{n,m_n}(x)|=O(\delta_n)$, so $\|R_a\|_{\delta_n}\le1+O(\delta_n)$ for every full block, while the possible shorter block has norm $O(1)$. Since $\prod_aR_a=e^{\phi_{n,k}(x)J}$, telescoping yields
\begin{equation}\label{eq:block-concatenation}
 \begin{aligned}
 \left\|\prod_aW_a-\prod_aR_a\right\|_{\delta_n}
 &\le O(s\sqrt{\delta_n})\exp\bigl(O(s\sqrt{\delta_n})\bigr)\\
 &\le\exp\Bigl(O\bigl((1+k\delta_n)\sqrt{\delta_n}\bigr)\Bigr)-1,
 \end{aligned}
\end{equation}
which establishes \eqref{main estimate}. \qed

\section{Forward inclusion II: rational case}\label{forward inclusion}

We now complete the proof of the forward inclusion at rational frequencies.

\begin{theorem}\label{main thm}\label{main thm-unconditional}
Let $\alpha=\frac{p}{q}\in\Q$ and let $\frac{p_n}{q_n}\to\alpha$ be a sequence of rationals. Then
\[
 \bigl|S_-(\alpha)\setminus S_-(\tfrac{p_n}{q_n})\bigr|\to0.
\]
\end{theorem}

By Theorem~\ref{estimate thm}, $C_n^{(m_n)}(x)$ is close to a rotation whose angle
may still depend on $x$. The normalization in Section~\ref{sec:normalization} gives a
cocycle close to a constant rotation. The key point is that, in a
suitable parameter, the normalized family is still uniformly monotone.
We can then repeat the argument of Section~\ref{sec:irrational-reducibility}.

\subsection{Normalization}\label{sec:normalization}
We use the assumptions and notation of Section~\ref{sec:perturbed-rotations}. 

Fix (and thus suppress) $E\in\mathrm I$.
Recall \eqref{eq:hatA-def}, where $A_n(x)=M_q^E(\tfrac{p_n}{q_n},x)$.
 Let $C_n^{(k)}(x)$ denote the $k$-step transfer matrix of $(\delta_n,C_n)$.
Since $q_n\delta_n=r_n\in\Z$ and $B$ is $1$-periodic, \eqref{monodromy-q_n} gives
\[
 C_n^{(q_n)}(x)
 = B(x)^{-1}\bigl[M_{q_n}^E(\tfrac{p_n}{q_n},x)\bigr]^q B(x).
\] 
Set $\beta_n=m_n-\delta_n^{-1}\in[0,1)$. 
By Theorem~\ref{estimate thm} (applied with $k=m_n$), $C_n^{(m_n)}(x)$ is analytically
$o(1)$-close to a rotation.

{
\begin{lemma}\label{lem:monodromy-reduction}
Suppose there exists $D_n\in C^\omega(\R,\SL(2,\R))$\footnote{not necessarily periodic.} such that
\begin{equation}\label{eq:pair-normalization}
 D_n(x+\delta_n)^{-1}C_n(x)D_n(x)=I.
\end{equation}
Let $\widetilde C_n^E(z)=D_n(\delta_n(z+\beta_n))^{-1}C_n^{(m_n)}(\delta_n z)D_n(\delta_n z)$.
Then $\widetilde C_n^E$ is $1$-periodic.
Moreover, for every $z\in\R$, writing $x=\delta_n z$, we have
\begin{equation}\label{eq:normalized-monodromy}
 (\widetilde C_n^E)^{(r_n)}(z)
 =(B(x)D_n(x))^{-1}\bigl[M_{q_n}^E(\tfrac{p_n}{q_n},x)\bigr]^q B(x)D_n(x),
\end{equation}
where $(\widetilde C_n^E)^{(r_n)}$ denotes the $r_n$-step transfer matrix of $(\beta_n,\widetilde C_n^E)$.
\end{lemma}}

\begin{proof}
Consider the cocycle
\[
 G_n:=(\beta_n\delta_n,C_n^{(m_n)}).
\]
Since $C_n$ is $1$-periodic, $T=(1,I)$ and $F_n=(\delta_n,C_n)$ form a commuting pair on the lift $\R$, defining a fibered $\Z^2$-action on $\R\times\R^2$ (see, e.g., \cite{AK06}).
Note that $G_n=T^{-1}F_n^{m_n}$, so $(F_n,G_n)$ is still a commuting pair. Moreover, $r_n\beta_n=m_nr_n-q_n\in\Z$ and
\begin{equation}\label{eq:pair-loop}
 T^{-r_n}F_n^{q_n} = F_n^{-(m_nr_n-q_n)}G_n^{r_n}.
\end{equation}

By \eqref{eq:pair-normalization}, $(0,D_n)^{-1}\circ F_n\circ(0,D_n)=(\delta_n,I)$.
Then by rescaling $x=\delta_n z$, it becomes $(1,I)$. Accordingly, $G_n$ becomes $(\beta_n,\widetilde C_n^E)$.
Since commutativity is preserved, $\widetilde C_n^E$ is $1$-periodic in $z$. Moreover, \eqref{eq:pair-loop} gives on $\T\times\R^2$
\[
\bigl(0,D_n(\delta_n\cdot)^{-1}C_n^{(q_n)}(\delta_n\cdot)D_n(\delta_n\cdot)\bigr)= (\beta_n,\widetilde C_n^E)^{r_n},
\]
which together with \eqref{eq:hatA-def} and \eqref{monodromy-q_n} implies \eqref{eq:normalized-monodromy}.
\end{proof}



{In particular, if $(\beta_n,\widetilde C_n^E)$ is analytically rotations reducible, then $E\in S_-(\tfrac{p_n}{q_n})$.
Indeed, since $r_n\beta_n\in\Z$, $(\widetilde C_n^E)^{(r_n)}(z)$ is conjugate to a rotation for every $z\in\R$.
Thus by \eqref{eq:normalized-monodromy}, $|\tr M_{q_n}^E(\tfrac{p_n}{q_n},x)|\le 2$ for every $x\in\T$.}
{To proceed as in Section~\ref{sec:irrational-reducibility}, we try to find $D_n$ satisfying \eqref{eq:pair-normalization} so that $\widetilde C_n^E$ is close to a constant rotation.
Recall that $C_n^{(m_n)}$ is already close to rotations. Thus if we can choose $D_n$ itself close to rotations, so is $\widetilde C_n^E$.}

{Such an expectation can be realized by the following reduction.
Notice that by Pan's normalization lemma \cite{Pan23}, if we start with a matrix close to $I$, the change of coordinates can also be chosen close to $I$.
Thus to find such a $D_n$, it suffices to first bring $C_n$ close to $I$ by rotations.
We borrow some idea of linearization to find such rotations.}

{It turns out that with such a choice of $D_n$, $\widetilde C_n^E$ is in fact close to a \emph{constant} rotation.
Intuitively speaking, after normalization the angle accumulated in $m_n$ steps is essentially determined by the average of $\psi_n$ over one period.
Such an average is independent of the initial phase, as mentioned at the beginning of Section~\ref{sec:perturbed-rotations}.}

With $\psi_n$ from \eqref{def-psi-n}, put
\[
 [\psi_n](E):=\int_\T\psi_n(x)\,dx,\qquad
 t_n(E):=\frac{[\psi_n](E)}{2\pi\delta_n},\qquad
 J_n:=t_n(\mathrm I).
\]
A direct calculation\footnote{It can also be used to  simplify the cancellation of $\partial_E B_n^E$ in Lemma~\ref{lem:key-measure}.} using \eqref{rat:rotation-form} gives
\[
\begin{aligned}
     -4\pi\partial_E\psi_E
 &=\tr\bigl(R_{\psi_E}^*J\partial_E R_{\psi_E}\bigr)\\
 &=\tr\bigl((B^E)^*(A^E)^*J(\partial_E A^E)B^E\bigr)+\tr\bigl((B^E)^*J(\partial_E B^E)
 -R_{\psi_E}^*(B^E)^*J(\partial_E B^E)R_{\psi_E}\bigr)\\
 &=\tr\bigl((B^E)^*(A^E)^*J(\partial_E A^E)B^E\bigr)>0,
\end{aligned}
\]
since $(A^E)^*J\partial_E A^E$ is positive definite by \eqref{eq:Schro-mono}.
Averaging \eqref{def-psi-n} over $\T$ yields, for all sufficiently large $n$,
\begin{equation}\label{eq:tn-derivative}
 c\le -\delta_n t_n'(E)\le C
 \qquad (E\in\mathrm I),
\end{equation}
so $t_n\colon\mathrm I\to J_n$ is a decreasing real-analytic diffeomorphism.



\begin{lemma}\label{lem:pair-normalization}
Let $\mathrm I\subset\operatorname{int}S_-(\tfrac{p}{q})\setminus\{E_1,\ldots,E_\ell\}$ be a compact interval.
There exists $h>0$ such that for all sufficiently large $n$ the following hold.
\begin{enumerate}[label=\textup{(\roman*)},leftmargin=*,itemsep=2pt]
\item {There exists $D_n=D_n^E(x)\in\SL(2,\R)$, real analytic in
  $(E,x)\in\mathrm I\times\R$, satisfying \eqref{eq:pair-normalization}, such that
  $\widetilde C_n^E$ defined in Lemma~\ref{lem:monodromy-reduction} belongs to
  $C^\omega_h(\T,\SL(2,\R))$ for every $E\in\mathrm I$.}
\item The family $C_t:=\widetilde C_n^{t_n^{-1}(t)}$, $t\in J_n$, satisfies
  \begin{equation}\label{eq:normalized-estimate}
   \sup_{t\in J_n}\|C_t-R_t\|_h=O(\sqrt{\delta_n})
  \end{equation}
  and, for some $a>0$ independent of $n$,
  \begin{equation}\label{eq:normalized-monotonicity}
   -C_t(z)^*J\partial_t C_t(z)\ge aI
   \qquad ((t,z)\in J_n\times\T).
  \end{equation}
\end{enumerate}
\end{lemma}

\begin{proof}
    Fix $n$ sufficiently large. Under $x=\delta_n z$, the analyticity
$|\Im x|\le\delta_n$ stated in Theorem~\ref{estimate thm} becomes $|\Im z|\le1$.
For (i), set $\theta_n(z):=\int_0^z\psi_n(\delta_n s)\,ds$ and
$P_n(z):=e^{\theta_n(z)J}$. By \eqref{eq:hatA-expansion} and \eqref{def-psi-n},
$C_n(\delta_n z)=e^{\psi_n(\delta_n z)J}+O(\delta_n)$.
For $0\le s\le1$ we have
\[
 |\psi_n(\delta_n(z+s))-\psi_n(\delta_n z)|
 \le \delta_n s\|\partial_x\psi_n\|_{\delta_n}.
\]
Since $\|\partial_x\psi_n\|_{\delta_n}=O(1)$, it follows
\[
 \theta_n(z+1)-\theta_n(z)
 =\int_0^1\psi_n(\delta_n(z+s))\,ds
 =\psi_n(\delta_n z)+O(\delta_n).
\]
Thus
\[
 \begin{aligned}
 E_n(z)&:=P_n(z+1)^{-1}C_n(\delta_n z)P_n(z)\\
 &=e^{(\psi_n(\delta_n z)-[\theta_n(z+1)-\theta_n(z)])J}
   +O(\delta_n)=I+O(\delta_n).
 \end{aligned}
\]
This holds uniformly for $E\in\mathrm I$, $z\in\R$, since $P_n(z)$ is a rotation. Moreover,
for $E$ in a fixed complex neighborhood $U$ of $\mathrm I$ (independent of $n$) and
$z\in[-1,1]+i[-1,1]$ (since $\theta_n$ is uniformly bounded on $[-1,2]+i[-1,1]$),
$E_n$ is jointly holomorphic, and $E_n=I+O(\delta_n)$ holds uniformly.

{Hence the principal logarithm $\varphi_n:=\log E_n$ satisfies}
\[
 \varphi_n\in C^\omega\bigl(\R\cup([-1,1]+i[-1,1]),\mathfrak{sl}(2,\R)\bigr),
 \qquad \sup_{E\in U}\|\varphi_n(E,\cdot)\|_{1,[-1,1]}=O(\delta_n).\footnotemark
\]
\footnotetext{Here $\|\cdot\|_{h,[a,b]}$ is the sup-norm on $[a,b]+i[-h,h]$.}

We apply the following  lemma in Pan's thesis, where $\mathfrak g$ is the Lie algebra of
a Lie subgroup $G\subset\mathrm{GL}(s,\R)$ and $C_0>0$ is a fixed constant.
\begin{lemma}[{\cite[Lemma~B.0.1]{Pan23}}]\label{lem:pan-normalization}
Let $h>0$, $a\in\N$. There exists a constant $C_1$ such that for any
$0<\epsilon<\frac{1}{6C_0C_1}$,
$\varphi\in C^\omega(\R\cup([-a,1] + i[-h,h]),\mathfrak g)$ satisfying
\[
 \|\varphi\|_{h,[-a,1]}\le\epsilon,
\]
there exists $\varphi'\in C^\omega({[-a,2]},\mathfrak g)$ solving the equation
\[
 \exp(\varphi'(x+1))\exp(\varphi(x))\exp(-\varphi'(x))=I
 \qquad {(x\in[-a,1])},
\]
and satisfying the estimate
\[
 \|\varphi'\|_{h,[-a,2]}\le 3C_1\|\varphi\|_{h,[-a,1]}.
\]
\end{lemma}

\begin{remark}\label{rem:pan-parameter}
From her proof, one can also conclude that if $\varphi$ depends
analytically on a parameter $E$, then so does $\varphi'$.
{The same estimate holds uniformly on any complex parameter neighborhood where the smallness hypothesis holds uniformly.}
\end{remark}

Applying Lemma~\ref{lem:pan-normalization} with $\mathfrak g=\mathfrak{sl}(2,\R)$ and $a=h=1$, we find $\varphi_n'\in C^\omega({[-1,2]},\mathfrak{sl}(2,\R))$, jointly holomorphic on $U\times([-1,2]+i[-1,1])$, such that
\[
 e^{\varphi_n'(z+1)}E_n(z)e^{-\varphi_n'(z)}=I,
 \qquad \sup_{E\in U}\|\varphi_n'(E,\cdot)\|_{1,[-1,2]}=O(\delta_n).
\]
Set $D_n(\delta_n z):=P_n(z)e^{-\varphi_n'(z)}$. By Remark~\ref{rem:pan-parameter}, $D_n$ is jointly real analytic on $\mathrm I\times{[-\delta_n,2\delta_n]}$, and
\[
 D_n(x+\delta_n)^{-1}C_n(x)D_n(x)
 =e^{\varphi_n'(z+1)}E_n(z)e^{-\varphi_n'(z)}=I
 \qquad {(x=\delta_n z,\ -1\le z\le1)}.
\]
{The relation $D_n(x+\delta_n)=C_n(x)D_n(x)$ extends $D_n$ real analytically to $\mathrm I\times\R$.}
For any fixed $h\in(0,1)$ and $z\in[0,1]+i[-h,h]$, both $z$ and $z+\beta_n$
lie in $[0,2]+i[-1,1]$ while $\delta_n z\in\T_{\delta_n}$, so
$\widetilde C_n^E\in C^\omega_h(\T,\SL(2,\R))$.

For (ii), we aim to show that
\begin{equation}\label{eq:normalized-rotation}
 \sup_{E\in\mathrm I}\|\widetilde C_n^E-R_{t_n(E)}\|_h=O(\sqrt{\delta_n})
\end{equation}
for any fixed $h\in(0,1)$.
Take $E\in\mathrm I$ and $z\in[0,1]+i[-h,h]$. By (i),
$D_n(\delta_n w)=e^{\theta_n(w)J}+O(\delta_n)$ for $w=z,z+\beta_n$, while Theorem~\ref{estimate thm} with $k=m_n$ yields
$C_n^{(m_n)}(\delta_n z)=e^{\phi_{n,m_n}(\delta_n z)J}+O(\sqrt{\delta_n})$.
{Substituting these estimates into the definition of $\widetilde C_n^E$, we obtain}
\[
 \begin{aligned}
 \widetilde C_n^E(z)
 &=D_n(\delta_n(z+\beta_n))^{-1}C_n^{(m_n)}(\delta_n z)D_n(\delta_n z)\\
 &=\exp\!\left[\left(-\int_0^{z+\beta_n}\psi_n(\delta_n s)\,ds
   +\phi_{n,m_n}(\delta_n z)+\int_0^z\psi_n(\delta_n s)\,ds\right)J\right]
   +O(\sqrt{\delta_n})\\
 &=\exp\!\left[\left(\phi_{n,m_n}(\delta_n z)
   -\int_0^{\beta_n}\psi_n(\delta_n(z+s))\,ds\right)J\right]+O(\sqrt{\delta_n}).
 \end{aligned}
\]

Note that
\begin{equation}\label{eq:phi-m_n}
 \begin{aligned}
 \phi_{n,m_n}(\delta_n z)-\int_0^{m_n}\psi_n(\delta_n(z+s))\,ds &=\sum_{j=0}^{m_n-1}\int_0^1
 \bigl[\psi_n(\delta_n(z+j))-\psi_n(\delta_n(z+j+s))\bigr]\,ds\\
 &=-\delta_n\int_0^1\int_0^s\partial_x\phi_{n,m_n}(\delta_n(z+t))\,dt\,ds
 =O(\delta_n),
 \end{aligned}
\end{equation}
where the last equality follows from \eqref{eq:full-block-phase-derivative}. Also, since $\delta_n(m_n-\beta_n)=1$, it follows by periodicity that
\[
 2\pi t_n(E)=\int_{\beta_n}^{m_n}\psi_n(\delta_n(z+s))\,ds,
\]
which proves \eqref{eq:normalized-rotation}.

For \eqref{eq:normalized-monotonicity}, put
$\widetilde B_n^E(z):=B^E(\delta_n z)D_n^E(\delta_n z)$.
By (i) and Cauchy's estimate on $U$,
\begin{equation}\label{eq:local-frame-energy-bounds}
 \|\widetilde B_n^E(z)\|+\|\partial_E\widetilde B_n^E(z)\|=O(1)
 \qquad ((E,z)\in\mathrm I\times[0,2]).
\end{equation}
Fix $E\in\mathrm I$ and $z\in[0,1]$. We omit the superscript $E$ and,
in $M_j$, the variables $(\tfrac{p_n}{q_n},\delta_n z)$. Since $B$ is $1$-periodic
and $m_n\delta_n=1+\beta_n\delta_n$, {it follows from \eqref{eq:hatA-def} that}
\[
 \begin{aligned}
 \widetilde C_n(z)
 &=D_n(\delta_n(z+\beta_n))^{-1}C_n^{(m_n)}(\delta_n z)D_n(\delta_n z)\\
 &=D_n(\delta_n(z+\beta_n))^{-1}B(\delta_n(z+\beta_n))^{-1}
   M_{qm_n} B(\delta_n z)D_n(\delta_n z)\\
 &=\widetilde B_n(z+\beta_n)^{-1}M_{qm_n}\widetilde B_n(z).
 \end{aligned}
\]
By a direct computation,
\begin{equation}\label{eq:normalized-energy-identity}
 (\widetilde C_n(z))^*J\partial_E\widetilde C_n(z)
 =\widetilde B_n(z)^*
 \bigl((M_{qm_n})^*J\partial_E M_{qm_n}\bigr)\widetilde B_n(z)+O(1),
\end{equation}
where the $O(1)$ error comes from \eqref{eq:local-frame-energy-bounds} and \eqref{eq:normalized-rotation}.

Since $q\ge2$, \eqref{eq:Schro-mono} ensures that $A_n(x)^*J\partial_E A_n(x)\ge c_0I$
uniformly in $n$, $E\in\mathrm I$, and $x\in\T$, so by the chain rule,
\[
 (A_n^{(m_n)})^*J\partial_E A_n^{(m_n)}
 \ge c_0\sum_{j=0}^{m_n-1}(A_n^{(j)})^*A_n^{(j)}.
\]
By \eqref{eq:hatA-def} and \eqref{main estimate},
\[
 A_n^{(j)}\widetilde B_n(z)
 =B(\delta_n(z+j))C_n^{(j)}(\delta_n z)D_n(\delta_n z)=O(1).
\]
As in \cite[p.~76]{LXZ2026Monotonicity}, we use $\det(A_n^{(j)}\widetilde B_n(z))=1$ to obtain
\[
 \lambda_{\min}\!\bigl((A_n^{(j)}\widetilde B_n(z))^*(A_n^{(j)}\widetilde B_n(z))\bigr)
 =\|A_n^{(j)}\widetilde B_n(z)\|^{-2}\ge c_1>0.
\]
Summing in $j$, we obtain
\begin{equation}\label{eq:normalized-energy-monotonicity}
 (\widetilde C_n^E(z))^*J\partial_E\widetilde C_n^E(z)\ge c\delta_n^{-1}I
 \qquad ((E,z)\in\mathrm I\times\T).
\end{equation}
Since $-dE/dt\asymp\delta_n$ by \eqref{eq:tn-derivative}, this proves \eqref{eq:normalized-monotonicity}.
\end{proof}

\subsection*{Proof of Theorem \ref{main thm}}
The argument follows the same scheme as the proof of Theorem~\ref{fn:irrational-theorem}.
Since $|S_-(\tfrac{p}{q})\setminus S_-(\tfrac{p_n}{q_n})|=0$ whenever $\tfrac{p_n}{q_n}=\tfrac{p}{q}$, we may assume $\tfrac{p_n}{q_n}\ne\tfrac{p}{q}$ and work in the setting of Section~\ref{sec:normalization}.

By Lemma~\ref{lem:simple roots}, $S_-(p/q)$ is a finite union of closed
intervals. Thus it suffices to show $|\mathrm I\setminus S_-(p_n/q_n)|\to0$
for every nondegenerate compact interval
$\mathrm I\subset\operatorname{int}S_-(p/q)\setminus\{E_1,\ldots,E_\ell\}$.
Below, constants depend only on $v,p,q,\mathrm I$ (the threshold for $n$ may
also depend on $\kappa$).

Fix $\kappa>0$ sufficiently small. Take $h>0$ and $C_t$ ($t\in J_n$) from Lemma~\ref{lem:pair-normalization}, and let $h_*$ and $\varepsilon_*=\varepsilon_*(h,\kappa,1/4)$ be the constants from Lemma~\ref{fn:hy-local} (with $\nu=1/4$). Choose $n$ large enough that $\sup_{t\in J_n}\|C_t-R_t\|_h<\varepsilon_*$.

For irrational $\beta$, it follows from \eqref{eq:normalized-estimate} that $\rho(\beta,C_t)$ admits a continuous lift $\rho_\beta(t)=2t+O(\sqrt{\delta_n})$ on $J_n$. Set
\[
 Y_\beta=\rho_\beta^{-1}(\mathcal D_\beta(\kappa)).
\]
Since $|J_n|\asymp\delta_n^{-1}$, the image $\rho_\beta(J_n)$ has length at least $1$ for large $n$, and therefore meets $\mathcal D_\beta(\kappa)$ by our choice of $\kappa$; in particular, $Y_\beta\ne\emptyset$.

Fix $t_0\in Y_\beta$. By Lemma~\ref{fn:hy-local}, there is a degree-zero conjugacy $U$ taking $(\beta,C_{t_0})$ to rotations with $\|U-I\|_{h_*}<1/4$. Keeping $U$ fixed as $t$ varies, put $\widehat C_t=U(\cdot+\beta)^{-1}C_t U$. By \eqref{eq:normalized-monotonicity}, we have $-(\widehat C_t)^*J\partial_t\widehat C_t\ge aU^*U\ge\frac{9}{16}aI$ and $\|\widehat C_t\|_0=O(1)$ for large $n$, so Lemma~\ref{lem:LXZ} implies $\partial_t\phi[\widehat C_t(z)](\Lambda_\theta)\ge b>0$ uniformly in $t,z,\theta$. In particular, $\rho_\beta$ is nondecreasing, and repeating the averaging argument from the proof of Theorem~\ref{fn:irrational-theorem} shows that
\[
 |\rho_\beta(t)-\rho_\beta(t_0)|\ge b|t-t_0|,\qquad t\in J_n.
\]
Thus \eqref{ot:afk-parameter-smallness} holds with $c=b$. Since $|\rho_\beta(J_n)|=2|J_n|+O(\sqrt{\delta_n})\le 3|J_n|$ for large $n$, we may apply Lemma~\ref{ot:afk-parameter} to get
\[
 b|J_n\setminus Y_\beta|\le C\bigl(1+|\rho_\beta(J_n)|\bigr)\kappa
 \le C'(1+|J_n|)\kappa.
\]

Now choose irrationals $\tilde\beta_j\to\beta_n$. Any $t\in\limsup_j Y_{\tilde\beta_j}$ belongs to $Y_{\tilde\beta_j}$ for infinitely many $j$, so by Lemma~\ref{fn:hy-local} there exists for each such $j$ a conjugacy $U_j$ for $(\tilde\beta_j,C_t)$ satisfying $\|U_j-I\|_{h_*}<1/4$ (hence $\|U_j\|_{h_*}<5/4$). By Lemma~\ref{fn:conjugacy-compactness}, $(\beta_n,C_t)$ is analytically rotations reducible.
{By the observation following Lemma~\ref{lem:monodromy-reduction}, we have $E=t_n^{-1}(t)\in S_-(\tfrac{p_n}{q_n})$.} Using $|dE/dt|\le\delta_n/c$ and $|J_n|\le C\delta_n^{-1}|\mathrm I|$ from \eqref{eq:tn-derivative}, we obtain
\[
 |\mathrm I\setminus S_-(\tfrac{p_n}{q_n})|
 \le\frac{\delta_n}{c}\liminf_j|J_n\setminus Y_{\tilde\beta_j}|
 \le C''\kappa.
\]
Letting $n\to\infty$ and then $\kappa\downarrow 0$, we conclude that $|\mathrm I\setminus S_-(\tfrac{p_n}{q_n})|\to 0$. \qed

\section{Backward inclusion\label{backward inclusion}}

\begin{theorem}\label{main thm-2}
Let $\alpha\in\R$ and let $\frac{p_n}{q_n}\to\alpha$ be a sequence of rationals. Then
\[
 \bigl|S_-(\tfrac{p_n}{q_n})\setminus S_-(\alpha)\bigr|\to0.
\]
\end{theorem}

When $\alpha\in\R\setminus\Q$, \cite{Shamis_2011} gives
\[
 \limsup_{n\to\infty}S_-(\tfrac{p_n}{q_n})
 \subseteq\{E:L(\alpha,E)=0\}=S_-(\alpha)
\]
modulo Lebesgue-null sets. 
Since all spectral sets lie in
$[-2-\|v\|_\infty,2+\|v\|_\infty]$, dominated convergence yields
$|S_-(\tfrac{p_n}{q_n})\setminus S_-(\alpha)|\to0$.

It therefore suffices to prove Theorem~\ref{main thm-2} for
$\alpha=\tfrac{p}{q}\in\Q$ and rational sequences $\tfrac{p_n}{q_n}\to\tfrac{p}{q}$,
where we may assume $(p_n,q_n)=1$ and $\tfrac{p_n}{q_n}\ne\tfrac{p}{q}$,
so $q_n\to\infty$.

\subsection{Hyperbolicity in $ \R\setminus S_-(\tfrac{p}{q})$}
Note that $\R \setminus S_-(\tfrac{p}{q}) = \bigcup_{k=0}^{q} \bigcup_{x \in \mathbb{T}} G_k(\tfrac{p}{q},x)$, where for $k = 1,\dots, q-1$, each $G_k(\tfrac{p}{q},x)$ denotes a bounded gap, and $G_q(\tfrac{p}{q},x)$, $G_0(\tfrac{p}{q},x)$ denote the two unbounded gaps.

Choose $C>2+\|v\|$. All energy sets in this section are understood to be restricted to $[-C,C]$. For any $\delta > 0$, we define the $\delta$-level set of the gap $G_k(\tfrac{p}{q},x)$, denoted by $\mathbf{I}_{x}^{k}(\delta)$, as:
$$\mathbf{I}_{x}^{k}(\delta) := \left\{ E \in G_k(\tfrac{p}{q},x)\cap[-C,C] : |\lambda_E(x)| \ge \delta \right\}.$$
where $\lambda_E(x)\in\R$ is determined by the eigenvalues $\pm\{ e^{\lambda_E(x)},e^{-\lambda_E(x)}\}$ of $M_q^E(\tfrac{p}{q},x)$.
Note that $\mathbf{I}_{x}^{k}(\delta)$ is a compact subset of $\overline{G_k(\tfrac{p}{q},x)}$ (possibly empty).

Since $E \mapsto \lambda_E(x)$ is continuous and positive inside the gap, we have the following convergence properties as $\delta \to 0$:
\begin{itemize}
    \item $|\overline{G_k(\tfrac{p}{q},x)}\setminus\mathbf{I}_{x}^{k}(\delta)|\to 0 $, i.e., the set $\mathbf{I}_{x}^{k}(\delta)$ expands to fill the gap;
    \item $\left| (\cup_{x\in\T}\overline{G_k(\tfrac{p}{q},x)}) \setminus (\cup_{x\in\T}\mathbf{I}_{x}^{k}(\delta)) \right|\to 0$.
\end{itemize}

Moreover, we have the following characterization for hyperbolicity.
\begin{lemma}\label{lem:hyp}
    Let $\frac{p_n}{q_n}\to \frac{p}{q}$ with $p_nq-q_np=r_n$, and let $s_n$ be positive integers satisfying $s_n\to\infty$ and $s_n|r_n|/q_n\to0$. Then for any $k$, $x_0\in\mathbb{T}$, and $\delta>0$, there exist a neighborhood $U$ of $x_0$, an absolute constant $c>0$ and $N>0$ such that for all $n>N$,
    \[
    \inf_{E\in \I_{x_0}^k(\delta),\,y\in U} \frac{1}{s_n}\ln\big\|M^E_{s_nq}\big(\tfrac{p_n}{q_n},y\big)\big\| \ge c\delta.
    \]
\end{lemma}
\begin{proof}
    
Fix $k$, $x_0\in\T$ and $\delta>0$. By continuity and compactness, for all $E\in \mathbf{I}_{x_0}^{k}(\delta)$, there exists a uniform small neighborhood $\mathcal{O}_{x_0}$ of $x_0$ such that for all $x\in\mathcal{O}_{x_0}$ we have $|\lambda_E(x)|>\delta/2>0$. Then, by Lemma \ref{lem:normalform-hyper}, there exists $B_E(x)\in C^\omega(\mathcal{O}_{x_0},\SL(2,\R))$ and $\sigma\in\{1,-1\}$ such that for all $x\in\mathcal{O}_{x_0}$, we have
\begin{equation}\label{eq:H}
    B_E(x)^{-1}M_q^E(\tfrac{p}{q},x)B_E(x)=\sigma\begin{pmatrix}
    e^{\lambda_E(x)}&\\& e^{-\lambda_E(x)} 
\end{pmatrix}
\end{equation}
with estimate $\|B_E(x)\|_{\mathcal{O}_{x_0}}\leq \sqrt{\frac{3\kappa}{\sinh(\delta/2)}}$, where $\kappa=\sup\limits_{(E,x)\in [-C,C]\times \T} \|M_q^E(\tfrac{p}{q},x)\|$.

Recall that
\[
M_{sq}^E\left(\frac{p_n}{q_n},x\right)=\prod_{j=0}^{s-1} M_q^E\left(\frac{p_n}{q_n},x+j q(\frac{p_n}{q_n}-\frac{p}{q})\right)=\prod_{j=0}^{s-1} M_q^E\left(\frac{p_n}{q_n},x+\frac{jr_n}{q_n}\right).
\]
Take $q_n$ large enough and set $s=s_n$ and $x_j=x_0+\frac{jr_n}{q_n}$, so that $s|r_n|/q_n\to0$ and $x_j\in\mathcal{O}_{x_0}$ for all $0\le j\le s$. By \eqref{eq:H},
\[
\begin{aligned}
    \prod_{j=0}^{s-1} M_q^E\Bigl(\frac{p_n}{q_n},x_j\Bigr)
    &=\prod_{j=0}^{s-1} \mathcal{R}(x_j)M_q^E\Bigl(\frac{p}{q},x_j\Bigr)\\
    &=B_E(x_s)\left[\prod_{j=0}^{s-1} B_E(x_{j+1})^{-1}\mathcal{R}(x_j) B_E(x_j) D_E(x_j)\right] B_E(x_0)^{-1},
\end{aligned}
\]
where \[
\mathcal{R}(x)=M_q^E\left(\frac{p_n}{q_n},x\right)M_q^E\left(\frac{p}{q},x\right)^{-1}, \quad D_E(x)=\sigma\begin{pmatrix}
    e^{\lambda_E(x)}&\\& e^{-\lambda_E(x)} 
\end{pmatrix}.
\]
By continuity of $M^E$ and $B_E$, uniformly for $0\le j<s$,
\[
 \|B_E(x_{j+1})^{-1} \mathcal{R}(x_j) B_E(x_j)-\mathrm{Id}\|\to 0
 \qquad\text{as }q_n\to+\infty.
\]

Finally, by a standard cone field argument and Lemma \ref{lem:normalform-hyper}, one has, uniformly for $E\in \mathbf{I}_{x_0}^{k}(\delta)$, \[
\left\|M_{sq}^E\left(\frac{p_n}{q_n},x_0\right)\right\|\geq e^{\delta s/3}\|B_E(x)\|_{\mathcal{O}_{x_0}}^{-2}\geq e^{\delta s/3} \frac{\sinh(\delta/2)}{3\kappa}\geq e^{c \delta s}.
\]
The same estimates hold uniformly for $y$ in a fixed smaller neighborhood $U\subset\mathcal O_{x_0}$.
\end{proof}

\subsection{Measure estimate for a single band}
Let $\mathcal{B}_m(\tfrac{p_n}{q_n},x)$ denote the $m$-th band.
\begin{lemma}\label{lem:key-measure}
    Fix $s_n\to\infty$ as in Lemma \ref{lem:hyp}. For any $m$, for $q_n$ large enough, \[
|\mathcal{B}_m(\tfrac{p_n}{q_n},x_0)\cap \mathbf{I}_{x_0}^{k}(\delta)|\lesssim \frac{1}{q_n}e^{-c\delta s_n}
    \]
    where the implicit constant may depend on $k,x_0,\delta$, but not on $m,n$.
\end{lemma}
\begin{proof}
Abbreviate $\B = \mathcal{B}_m(\tfrac{p_n}{q_n},x_0)$ and $\I = \mathbf{I}_{x_0}^{k}(\delta)$. 
By Floquet theory, for any $E$ in the interior of $\B$, we have $|\operatorname{tr} M^E_{q_n}(\tfrac{p_n}{q_n},x_0)| < 2$. Together with Lemma \ref{lem:normalform-elliptic}, this implies the existence of $B_n^E(x_0) \in C^\omega(\B^{\mathrm{int}}, \SL(2,\R))$ such that
\begin{equation}\label{eq:conj}
   B_n^E(x_0)^{-1} M_{q_n}^E\bigl(\tfrac{p_n}{q_n},x_0\bigr) B_n^E(x_0) = R_{\psi_E(x_0)},
\end{equation}
where $\psi_E(x_0): \B^{\mathrm{int}} \to (0,1/2)$ (or $(1/2,1)$) is a strictly decreasing $C^1$ diffeomorphism. By continuity, $\psi_E(x_0)$ extends to a strictly decreasing homeomorphism on $\B$, with image either $[0,1/2]$ or $[1/2,1]$.

Consider the projective action $\phi[R_{\psi_E(x_0)}](\Lambda_\theta)$ associated with $R_{\psi_E(x_0)}$. Since the action is by $\mathrm{SO}(2,\mathbb{R})$, it can be taken to be precisely $2\psi_E(x_0)$, which is independent of the choice of $\Lambda_\theta$. Consequently, for any fixed $\Lambda_\theta$, the map $\phi[R_{\psi_E(x_0)}](\Lambda_\theta): \B \to \R$ is strictly decreasing in $E$. Moreover, an equivalent characterization of $\B$ follows: for any fixed Lagrangian line $\Lambda_\theta$, the image of $\phi[R_{\psi_E(x_0)}](\Lambda_\theta)$ restricted to $\B$ is either $[0,1]$ or $[1,2]$.

Let $\K = \B \cap \I$. To estimate the length of $\K$, we apply the Lagrange mean value theorem. Since the function $E \mapsto \phi[R_{\psi_E(x_0)}](\Lambda_\theta)$ is continuous on $\B$ and differentiable on $\B^{\mathrm{int}}$, we have
\begin{equation}\label{eq:K}
    |\K| \leq \left(\inf_{E \in \K^{\mathrm{int}}} \bigl( -\partial_E \phi[R_{\psi_E(x_0)}](\Lambda_\theta) \bigr)\right )^{-1}
      = \left( 2 \inf_{E \in \K^{\mathrm{int}}} \bigl( -\partial_E \psi_E(x_0) \bigr)\right)^{-1}.
\end{equation}

Using \eqref{eq:conj} and Lemma \ref{lem:LXZ}, and $M^E,B^E\in \mathrm{SL}(2,\R)$, we derive an alternative formula for the derivative of the projective action (omitting $x_0$ from the notation for brevity, and take frame $v=v_\theta$ with $\|v\|=1$):
\[
\begin{aligned}
    \partial_E\phi[R_{2\psi_E}](\Lambda_\theta) 
    &= \partial_E\phi\left[(B_n^E)^{-1}M_{2q_n}^E B_n^E\right](\Lambda_\theta)\\
    &= -\frac{1}{\pi}v^* \left((B_n^E)^{-1}M_{2q_n}^E B_n^E \right)^* J \, \partial_E \left((B_n^E)^{-1}M_{2q_n}^E B_n^E \right)v\\
    &= -\frac{1}{\pi}\bigg\{ (B_n^E v)^* (M_{2q_n}^E)^* J \, (\partial_E M_{2q_n}^E) (B_n^Ev) \\
    &\qquad\qquad + v^* (B_n^E)^* J \, (\partial_E B_n^E)v  - (R_{2\psi_E}v)^* (B_n^E)^* J \, (\partial_E B_n^E) (R_{2\psi_E}v) \bigg\}.
\end{aligned}
\]
Since $\partial_E\phi[R_{2\psi_E}](\Lambda_\theta) =4 \,\partial_E \psi_E$, the left-hand side is independent of the choice of $\Lambda_\theta$. Exploiting this freedom, for each $E$, we will select a suitable Lagrangian $\Lambda(E)$ such that the second and third terms cancel out. To this end, without loss of generality, we assume that the eigenvalues of $(B_n^E)^* J \partial_E (B_n^E)$ are distinct; the case of coincident eigenvalues is straightforward, since then $(B_n^E)^* J \partial_E (B_n^E)=\lambda I$, so the second and third terms cancel each other automatically. For distinct eigenvalues this is achieved by the following observation.
\begin{lemma}\label{lem:quadratic}
    Let $A$ be a $2 \times 2$ real symmetric matrix with distinct eigenvalues $\lambda_1, \lambda_2$. For any $\alpha\in\mathbb R,$ there exist unit vectors $u, w$ with $R_{\alpha}u=w$ or $R_{\alpha}w=u$ such that $u^* A u - w^* A w = 0$.
\end{lemma}
\begin{proof}
Since $A$ is real symmetric, there exists a real orthonormal eigenbasis $\{e_1, e_2\}$ such that $A e_i = \lambda_i e_i$.
We define the vectors $u$ and $w$ as:
\begin{equation}\label{eq:vw}
    \begin{aligned}
    u &= \cos(\pi\alpha) e_1 + \sin(\pi \alpha) e_2=\begin{pmatrix}
        e_1 &e_2
    \end{pmatrix}R_{ \alpha/2}\begin{pmatrix}
        1\\0
    \end{pmatrix}, \\ 
    w &=\cos(\pi\alpha)  e_1 - \sin(\pi\alpha) e_2=\begin{pmatrix}
        e_1 &e_2
    \end{pmatrix}R_{-\alpha/2}\begin{pmatrix}
        1\\0
    \end{pmatrix}.
\end{aligned}
\end{equation}
A simple computation shows $u^* A u = w^* A w$ and $R_{-\sigma\alpha}u=w$, where $\sigma=\det \begin{pmatrix}
    e_1 & e_2
\end{pmatrix}$.
\end{proof}
\begin{remark}\label{rem:choice-v}
    The same conclusion holds for the alternative choice
\begin{equation}\label{eq:choice-v}
     u =\begin{pmatrix}
    e_1 & e_2
\end{pmatrix} R_{\alpha/2} \begin{pmatrix} 0 \\ 1 \end{pmatrix}, \qquad
        w = \begin{pmatrix}
    e_1 & e_2
\end{pmatrix} R_{-\alpha/2} \begin{pmatrix} 0 \\ 1 \end{pmatrix}.
\end{equation}
\end{remark}

For each $E\in\B^{\mathrm{int}}$, applying Lemma \ref{lem:quadratic} for $A=\left(B_n^E \right)^* J \partial_E \left(B_n^E \right)$ and $\alpha=2\psi_E$, and choosing $v$ to be either $u$ or $w$ as defined in \eqref{eq:vw}, the second and third terms cancel. The derivative is thus determined solely by the first term, that is, \begin{equation}\label{eq:firstterm}
    \partial_E\phi[R_{2\psi_E}](\Lambda_\theta) = -\frac{1}{\pi}(B_n^Ev)^* (M_{2q_n}^E)^* J \partial_E M_{2q_n}^E (B_n^E v )
\end{equation} Applying the chain rule to $M_{2q_n}^E=\prod_{j=0}^{q_n-1}M_2^E(x+2j \tfrac{p_n}{q_n})$, we obtain:
\[
 (B_n^Ev)^* (M_{2q_n}^E)^* J \partial_E M_{2q_n}^E (B_n^E v )=\sum_{j=0}^{q_n-1} v _j^* M_{2}^E(x_0+2j \tfrac{p_n}{q_n})^* J\partial_E  M_{2}^E(x_0+2j \tfrac{p_n}{q_n}) v _j
\]
where $ v _j=M^E_{2j}(x_0)B_n^E v $. By \eqref{eq:Schro-mono} (monotonicity of $M_2^E$), we have 
\begin{equation}\label{eq:chainrule}
    (B_n^E v )^* (M_{2q_n}^E)^* J \partial_E M_{2q_n}^E (B_n^E v )\geq \left(\inf_{E\in\B}\inf_{\|v\|=1,x\in\T}\Psi_{M_2^E}(v,x)\right)\cdot \sum_{j=0}^{q_n-1}\| M_{2j}^E(x_0)B_n^E v \|^2.
\end{equation}
where $\Psi_{M^E_2}(v,x):= v^* (M_2^E(x))^* J\partial_E M_2^E(x)v$.

Note that by Lemma \ref{lem:hyp}, for $q_n$ large enough, we have for all $E\in\I$ and all $y\in U$,
\[
\|M_{2qs_n}^E(\tfrac{p_n}{q_n},y)\|\ge e^{c\delta s_n}.
\]
For $E\in\K\cap\B^{\mathrm{int}}$, put $F_j=M_{2j}^E(\tfrac{p_n}{q_n},x_0)B_n^E$. By equidistribution, at least $c_Uq_n$ indices $0\le j<q_n$ satisfy $x_0+2j p_n/q_n\in U$. For each such $j$, since $\det F_j=1$, we have 
\[
\begin{aligned}
\frac{\|F_j\|^2+\|F_{j+qs_n}\|^2}{2}
&\ge \|F_j\|\,\|F_{j+qs_n}\|
\ge \|F_{j+qs_n}F_j^{-1}\|=\|M_{2qs_n}^E(\tfrac{p_n}{q_n},x_0+2j\tfrac{p_n}{q_n})\|
\ge e^{c\delta s_n}.
\end{aligned}
\]
Since $F_{j+q_n}=F_jR_{2\psi_E}$, the norms are $q_n$-periodic, so
\[
\sum_{j=0}^{q_n-1}\|F_{j+qs_n}\|^2
=\sum_{j=0}^{q_n-1}\|F_j\|^2.
\]
Summing over these indices counts each norm at most twice, giving
\[
\sum_{j=0}^{q_n-1}\|F_j\|^2\ge c_Uq_ne^{c\delta s_n}.
\]
By Remark \ref{rem:choice-v}, the two cancelling choices form an orthonormal basis. Thus one can always set $v$ to be $u$ or $w$ as defined in \eqref{eq:vw} or \eqref{eq:choice-v} such that
\begin{equation}\label{eq:M}
    \begin{aligned}
    \sum_{j=0}^{q_n-1}\| M_{2j}^E(x_0)B_n^E v\|^2&\geq \frac12\sum_{j=0}^{q_n-1}\|F_j\|^2\geq \frac{c_U}{2}q_ne^{c\delta s_n}.
\end{aligned}
\end{equation}
  By compactness of $[-C,C]\times\T\times S^1$, there is $c_0>0$ such that \begin{equation}\label{eq:infbd}
\inf_{E\in[-C,C]}\inf_{\|v\|=1,x\in\T}\Psi_{M_2^E}(v,x)>c_0>0
\end{equation} 
Combining \eqref{eq:K},\eqref{eq:firstterm}-\eqref{eq:infbd}, one has $|\K|\le \left(\inf_{E \in \K^{\mathrm{int}}} \bigl( -\partial_E \phi[R_{\psi_E(x_0)}](\Lambda_\theta) \bigr)\right )^{-1}\le \frac{C_{\delta,x_0}}{q_n}e^{-c\delta s_n}$.
\end{proof}
\subsection{Covering argument}  

For the two unbounded gaps $G_q(\tfrac{p}{q},x) $, $G_0(\tfrac{p}{q},x)$, their nested structure allows us to choose, for each $k\in\{0,q\}$, a phase $x_k=x_k(\delta)$ for which $\bigcup_x\mathbf I_x^k(\delta)=\mathbf I_{x_k}^k(\delta)$ and apply Lemma \ref{lem:key-measure} directly, yielding the estimate
\begin{equation}\label{eq:key-measure2}
    \bigl|\mathcal{B}_m(\tfrac{p_n}{q_n},x_k) \cap \bigl(\bigcup_{x\in\mathbb{T}} \mathbf{I}_{x}^{k}(\delta)\bigr)\bigr| \le \frac{C_\delta}{q_n}e^{-c\delta s_n}, \quad k=0,q.
\end{equation}
In contrast, for the bounded gaps $G_k(\tfrac{p}{q},x)$ with $k = 1,\dots,q-1$, a more delicate analysis is required. These gaps may degenerate (i.e., become empty) for certain $x$, so Lemma \ref{lem:key-measure} alone is insufficient. The reason is that one cannot in general cover the entire set $\bigcup_{x\in\mathbb{T}} \mathbf{I}_{x}^{k}(\delta)$ using only finitely many intervals $\mathbf{I}_{x_i}^{k}(\delta)$. 
It is therefore necessary to perform a singular analysis at these zero points. 
A typical example is depicted in the figure below (a schematic diagram).
\begin{center}
    
\begin{tikzpicture}[scale=1.2]

\draw[->] (1,-2) -- (5.2,-2)
  node[above right] {$G_k(\tfrac{p}{q},x)$};
\draw[->] (1,-2) -- (1,2)
  node[below right] {$x$}; 
\draw (1, 1.5) -- (1.1, 1.5);
\draw (1, -1.5) -- (1.1, -1.5);
\node[right] at (1.1,1.5) {1};
\node[right] at (1.1,-1.5) {0};

\coordinate (A) at (2, 1.5);
\coordinate (B) at (3.9, 0);
\coordinate (C) at (5, 0);
\coordinate (E) at (2,-1.5);

\draw[dashed,thick,red](3.55,1.6)--(3.55,-1.6);
\draw[dashed,thick,red](3.3,1.6)--(3.3,-1.6);

\draw[thick,blue]
  (A)--(C)--(E);

\coordinate (M) at (2, -2);
\coordinate (N) at (5, -2);
\draw[<->,thick,red]
  (M)--(N);

\coordinate (A1) at (3,1.5);
\coordinate (E1) at (3,-1.5);

\filldraw[
  pattern=north east lines,
  pattern color=blue,
  draw=blue,
  thick
]
  (A)--(C)--(E)
  --(E1)--(B)--(A1)--cycle;

\draw[thick,blue] (A)--(A1);
\draw[thick,blue] (E)--(E1);
\draw[thick,blue] (B)--(A1);
\draw[thick,blue] (B)--(E1);

\end{tikzpicture}

\end{center}

Recall from Section \ref{sec:periodicSO} that the bounded gap $G_k(\tfrac{p}{q},x)$ is flanked by two continuous boundary curves $L_-^k(x) \le L_+^k(x)$. 
Fix $k \in \{1,\dots,q-1\}$. If $L_-^k$ and $L_+^k$ coincide identically, there is nothing to do. Otherwise, denote
$$r^k(E) = \sup_{x \in \mathbb{T}} \{ |G_k(\tfrac{p}{q},x)| : E \in G_k(\tfrac{p}{q},x) \}.$$
For a given $\gamma > 0$, we split the set $\bigcup_{x\in\mathbb{T}}G_k(\tfrac{p}{q},x)$ into two parts: 
$$S_1^k(\gamma) := \{E : r^k(E) < \gamma\} \quad \text{and} \quad S_2^k(\gamma) := \{E : r^k(E) \ge \gamma\}.$$

Observe that $S_1^k(\gamma)$ decreases to the empty set as $\gamma\to0$, since every energy in the union of the gaps belongs to a gap of positive width. By continuity of measure from above, it follows that $|S_1^k(\gamma)|\to0$ as $\gamma\to0$.

As for the set $S_2^k(\gamma)$, by definition, every $E \in S_2^k(\gamma)$ is covered by some gap $G_k(\tfrac{p}{q}, x)$ having length at least $\gamma/2$. Taking a finite subcover and refining it if necessary, we may assume that every point of their union is contained in at most two distinct intervals. Consequently, the number $N^k$ of selected intervals satisfies $N^k\leq4|\cup_{x\in\T}G_k(\tfrac{p}{q},x)|/\gamma$. Label these gaps by $\{G_k(\tfrac{p}{q},e^{k}_j)\}$.

Since the potential $v$ and $\tfrac{p}{q}$ are fixed, $\gamma N^k$ is bounded independently of the approximants $\tfrac{p_n}{q_n}$.

\hspace{2em}

We split the set $\R\setminus S_-(\tfrac{p}{q}) = \cup_{k=0}^q\cup_{x\in\T} G_k(\tfrac{p}{q},x)$ into three parts:
\begin{enumerate}
    \item the two unbounded gaps $\cup_{x\in\T}G_k(\tfrac{p}{q},x)$, $k=0,q$;
    \item $\cup_{k=1}^{q-1} S_1^k(\gamma)$;
    \item $\cup_{k=1}^{q-1} S_2^k(\gamma)$.
\end{enumerate}

For $k\in\{1,\dots,q-1\}$, for $q_n$ large enough, we have estimate
\[
\begin{aligned}
 \sum_{j=1}^{N^k}\bigg| \mathcal{B}_m(\tfrac{p_n}{q_n},e_j^k) \cap \mathbf{I}_{e^{k}_j}^{k}(\delta) \bigg| \le \frac{C_{\delta,\gamma}N^k}{q_n}e^{-c\delta s_n}.
\end{aligned}
\]
Since there are at most $q_n$ many bands at each fixed phase and $S_-(\tfrac{p_n}{q_n})\subseteq\bigcup_{m=1}^{q_n}\mathcal B_m(\tfrac{p_n}{q_n},e_j^k)$, the total measure of $S_-(\tfrac{p_n}{q_n})\cap \left(\cup_{k=1}^{q-1} \bigcup_{j=1}^{N^k} \mathbf{I}_{e^{k}_j}^{k}(\delta)\right)$ is bounded by a constant times\[
\sum_{k=1}^{q-1}N^k\cdot q_n\frac{C_{\delta,\gamma}}{q_n}e^{-c\delta s_n}
\lesssim C_{\delta,\gamma}\gamma^{-1}e^{-c\delta s_n}.
\]
Here $C_{\delta,\gamma}$ is independent of $n$.

Secondly, by \eqref{eq:key-measure2}, we have for $k\in\{0,q\}$ $$\left| S_-(\tfrac{p_n}{q_n})\cap (\cup_{x\in\T}\mathbf{I}_{x}^{k}(\delta)) \right|\le C_\delta e^{-c\delta s_n}.$$

Finally, using the notation $o_{\delta\to 0}(1)$ (resp. $o_{\gamma\to 0}(1)$) to denote a quantity that tends to $0$ as $\delta\to 0$ (resp. $\gamma\to 0$), we have
\begin{enumerate}
    \item For $k\in\{0,q\}$, $\left| (\cup_{x\in\T}\overline{G_k(\tfrac{p}{q},x)}) \setminus (\cup_{x\in\T}\mathbf{I}_{x}^{k}(\delta)) \right|=o_{\delta\to 0}(1)$;
    \item $\left| (\cup_{k=1}^{q-1}\cup_{x\in\T}\overline{G_k(\tfrac{p}{q},x)}) \setminus (\cup_{k=1}^{q-1} S_2^k(\gamma))\right|\leq 
    \sum_{k=1}^{q-1}|S_1^k(\gamma)|=o_{\gamma\to 0}(1)$;
    \item $\bigg|\cup_{k=1}^{q-1}\left( S_2^k(\gamma)\setminus\bigcup_{j=1}^{N^k} \mathbf{I}_{e^{k}_j}^{k}(\delta)\right)\bigg|\leq \sum_{k=1}^{q-1}N^k\cdot o_{\delta\to 0}(1)\lesssim \gamma^{-1}o_{\delta\to 0}(1) $
\end{enumerate}

In summary, we have \[
\bigg|S_-(\tfrac{p_n}{q_n})\cap \left(\R\setminus S_{-}(\tfrac{p}{q})\right)\bigg|
\lesssim C_{\delta,\gamma}(1+\gamma^{-1}) e^{-c\delta s_n} + o_{\gamma\to0}(1) + (1+\gamma^{-1})\, o_{\delta\to0}(1).
\]

Since $s_n\to\infty$, by taking limits in the order
\[
\lim_{\gamma\to0}\lim_{\delta\to0}\limsup_{q_n\to\infty} (\text{meas}) = 0,
\]
which means as $q_n \to \infty$, $S_{-}(\tfrac{p_n}{q_n})$ will eventually escape $\R\setminus S_{-}(\tfrac{p}{q})$ in measure. \qed

\subsection*{Proof of Theorem~\ref{thm-FNm}}
By Theorems~\ref{fn:irrational-theorem}, \ref{main thm}, and~\ref{main thm-2}, we have
\[
 d\bigl(S_-(\tfrac{p_n}{q_n}),S_-(\alpha)\bigr)
 =\bigl|S_-(\tfrac{p_n}{q_n})\setminus S_-(\alpha)\bigr|
 +\bigl|S_-(\alpha)\setminus S_-(\tfrac{p_n}{q_n})\bigr|
 \to 0
\]
for every $\alpha\in\R$ and every sequence of rationals $\frac{p_n}{q_n}\to\alpha$.

Given any $\alpha\in\R$ and any sequence $\alpha_n\to\alpha$ in $\R$, we can pick, for each $n\ge 1$, a rational number $r_n$ such that
\[
 |r_n-\alpha_n|<\frac{1}{n}
 \qquad\text{and}\qquad
 d\bigl(S_-(r_n),S_-(\alpha_n)\bigr)<\frac{1}{n}.
\]
Then $r_n\to\alpha$, so $d(S_-(r_n),S_-(\alpha))\to 0$, and the triangle inequality implies
\[
 d\bigl(S_-(\alpha_n),S_-(\alpha)\bigr)
 \le d\bigl(S_-(\alpha_n),S_-(r_n)\bigr)+d\bigl(S_-(r_n),S_-(\alpha)\bigr)
 <\frac{1}{n}+d\bigl(S_-(r_n),S_-(\alpha)\bigr)\to 0. \qed
\]

\appendix

\section{Original proof}\label{sec:slow-drift}
\subsection{Forward inclusion under slow drift}

{ In this section, we are going to present a somewhat similar route toward Theorem~\ref{main thm-unconditional} under the slow-drift assumption that $|r_n|^3/q_n\to0.$}

{The idea goes as follows. Recall that the key point of showing results like in Theorem~\ref{main thm-unconditional} is to choose good energies of large measure inside $S_-(p/q)$ so that the monodromy cocycle at frequency $p_n/q_n$ is rotations reducible. Instead of choosing good energies with Diophantine rotation number, the stronger assumption $|r_n|^3/q_n\to0$ allows us to choose energies directly by Floquet theory.

In particular, the slow drift condition $|r_n|^3/q_n\to0$ gives the following uniform estimate for the \textit{gap heights} for $E\in S_-(p/q)$ with respect to $S_-(p_n/q_n).$ Denote the gap height $$H_n(E):=\sup_{x\in\mathbb T}\max\{0,|\tr M_{q_n}(p_n/q_n,x)|-2\}.$$

Then we have the following estimate

\begin{theorem}\label{thm: gap height decay}
    Assume $|r_n|^3/q_n\to0$, and let the finite set $F=\partial S_-(p/q)\cup\{E_1,\ldots,E_\ell\}$
be from Lemma~\ref{lem:simple roots}. Then for any compact set $K\subset S_-(p/q)\setminus {F},$ we have $$H_n(E)\rightrightarrows0\text{ on }K.$$
\end{theorem}

Note that this uniform decay of gap heights may fail with general condition $|r_n|/q_n\to0$ even when the size of $K$ is small; see Section~\ref{exa}. In other words, one cannot expect uniform gap height decay merely using KAM scheme over rotation numbers.
}

Using Theorem~\ref{estimate thm}, we now prove the forward inclusion at rational frequencies directly via the trace under the slow-drift condition $|r_n|^3/q_n\to 0$.

{ As a corollary of Theorem~\ref{thm: gap height decay} and Lemma~\ref{discriminant}, we then have another route toward the following version of Theorem~\ref{main thm-unconditional} with slow drift condition.}

\begin{theorem}\label{rat:forward-theorem}
Let $\tfrac{p}{q}\in\Q$ and suppose a sequence of rationals $\frac{p_n}{q_n}$ satisfies
\[
\frac{r_n}{q_n}:=q\left(\frac{p_n}{q_n}-\frac{p}{q}\right),\qquad
\frac{|r_n|^{3}}{q_n}\to 0 .
\]
Then
\[
\bigl|S_{-}(\tfrac{p}{q})\setminus S_{-}(\tfrac{p_n}{q_n})\bigr|\to 0.
\]
\end{theorem}

We use two auxiliary estimates: a Koksma-type oscillation bound for $C^r$ Riemann sums (proved in Appendix~\ref{sec:ApdxA}), and the discriminant preimage estimate of \cite[Corollary~6.1]{JM2012} for $t_{\frac{p}{q}}(x,E):=\tr M_q^E(\tfrac{p}{q},x)$ (which holds for general $\frac{p}{q}$ without assuming $(p,q)=1$, since the absolute values of the local extrema of $t_{\frac{p}{q}}(x,\cdot)$ are always at least $2$).

\begin{lemma}\label{lem:oscillation}
If $(p,q)=1$ and $f\in C^r(\mathbb T,\C)$ with $r\geq 2$, then
\[
 \left|\sum_{k=0}^{q-1}f(x+k\tfrac{p}{q})-q\int_{\mathbb T} f(x)\,dx\right|=O(q^{-r+1}),
\]
where the implicit constant depends only on the $C^r$ norm of $f$.
\end{lemma}

\begin{lemma}[{\cite[Corollary 6.1]{JM2012}}]\label{discriminant}
For a fixed $x\in\mathbb T$, and $0\leq a\leq 2$, $b>a$, or $-2\leq b\leq 0$, $a<b$,
\[
 \left|t_{\frac{p}{q}}(x,\cdot)^{-1}(a,b)\right|\leq 4(2+\Vert v\Vert_{\mathbb T})\max\Bigl(\frac{|b-a|}{2},\sqrt{\frac{|b-a|}{2}}\Bigr).
\]
\end{lemma}

\begin{proof}[Proof of Theorem~\ref{rat:forward-theorem} modulo Theorem~\ref{thm: gap height decay}] For small $\epsilon>0,$ choose $K\subset S_-(p/q)\setminus F$ so that $|S_-(p/q)\setminus K|<\epsilon.$ Moreover, by Theorem~\ref{thm: gap height decay} and Lemma~\ref{discriminant}, $|K\setminus S_-(p_n/q_n)|<\epsilon$ for sufficiently large $n.$ Then the proof finished by triangular inequality.
    
\end{proof}

\begin{proof}[Proof of Theorem~\ref{thm: gap height decay}]
For constant $v$ the conclusion is immediate, so assume $v$ is nonconstant.
Recall the finite set $F=\partial S_-(p/q)\cup\{E_1,\ldots,E_\ell\}$
from Lemma~\ref{lem:simple roots} and Section~\ref{forward inclusion}. { Fix a compact set $K\subset S_-(p/q)\setminus F$. }
Finitely many compact intervals
$\mathrm I\subset\operatorname{int}S_-(p/q)\setminus\{E_1,\ldots,E_\ell\}$ cover $K$.
On each, the normal form \eqref{rat:rotation-form} is jointly analytic,
and, by Section~\ref{sec:perturbed-rotations}, all zeros of
$\sin(2\pi\psi_E)$ are simple.


We may take $r_n\ne0$, since $r_n=0$ gives $p_n/q_n=p/q$.
Set $\delta_n=r_n/q_n\to0$.
If for some \(E\in K\) there is \(x\in\T\) such that
\[
\abs{\tr\bigl(M_{q_n}^E(\tfrac{p_n}{q_n},x)^{q}\bigr)}>2,
\]
then by \eqref{monodromy-q_n} and Theorem~\ref{estimate thm} applied on each interval $\mathrm I$ above with $A_n(x)=M_q^E(\tfrac{p_n}{q_n},x)$ and $k=q_n$, we obtain from \eqref{main estimate} that
\begin{equation}\label{rat:trace-estimate}
\tr\bigl(M_{q_n}^E(\tfrac{p_n}{q_n},x)^q\bigr)
 =2\cos\phi_{n,q_n}(x)+O_\delta\!\left(\sqrt{|r_n|^3/q_n}\right).
\end{equation}
Indeed, $B(x+q_n\delta_n)=B(x)$, so $C_n^{(q_n)}(x)=B(x)^{-1}[M_{q_n}^E(\tfrac{p_n}{q_n},x)]^q B(x)$, and since $|r_n|\ge1$,
\[
 (1+q_n|\delta_n|)\sqrt{|\delta_n|}
 =(1+|r_n|)\sqrt{\frac{|r_n|}{q_n}}
 \le2\sqrt{\frac{|r_n|^3}{q_n}}\to0.
\]
The estimate is uniform in the phase and on the finitely many intervals covering $K$.
At the chosen phase, the absolute trace is therefore
$2+O_\delta(\sqrt{|r_n|^3/q_n})$.

The $q_n$ terms in $\phi_{n,q_n}$ from \eqref{def-psi-n}
traverse the reduced orbit $(r_n,q_n)$ times.
By Lemma~\ref{lem:oscillation} and the uniform $C^2$ bound on $\psi_n$,
\[
 \|\phi_{n,q_n}-q_n\widehat{\psi_n}_0\|_0
 =O_\delta\!\left(\frac{(r_n,q_n)^2}{q_n}\right)
 =o\!\left(\sqrt{|r_n|^3/q_n}\right),
\]
since $(r_n,q_n)\le|r_n|$ and $\delta_n\to0$.
Combining \eqref{rat:trace-estimate} with the assumed inequality and the oscillation estimate above, we have that there is a sufficiently large constant $C_\delta>0$ so that for any  \(x\in\TT\),
and all sufficiently large $n$,
\[
\abs{\tr\bigl(M_{q_n}^E(\tfrac{p_n}{q_n},x)^{q}\bigr)}
\in\Bigl(2-C_\delta\sqrt{\tfrac{|r_n|^{3}}{q_n}},\;
2+C_\delta\sqrt{\tfrac{|r_n|^{3}}{q_n}}\Bigr).
\] Then the proof finished by $|r_n|^3/q_n\to0$
\end{proof}

\subsection{Example of pointwise failure along unrestricted rational
approximants}\label{exa}

\begin{example}\label{ex}
Let $v(x)=\cos(2\pi x)$. There is a dense set $D\subset(-1/2,1/2)$ such that for each $E_*\in D$, there exists a sequence of reduced rationals $\alpha_n=p_n/q_n\to 0$, with $q_n\to\infty$ and $p_n^3/q_n\to\infty$, such that
\[
 \inf_{x\in\mathbb T}\bigl|\operatorname{tr}M_{q_n}^{E_*}(\alpha_n,x)\bigr|
 \longrightarrow\infty.
\]
Nevertheless, $S_-(0)=[-1,1]$, and the one-step matrices satisfy
\[
 \bigl|\operatorname{tr}M^{E_*}(x)\bigr|<\frac{3}{2}
 \qquad\text{for every }x\in\mathbb T.
\]
Thus uniformly elliptic one-step matrices can produce strongly hyperbolic full-period monodromies even as the frequency tends to zero, showing that the trace estimate \eqref{rat:trace-estimate} fails without a slow-drift restriction.
\end{example}

\begin{proof}
It suffices to find such an $E_*$ in every nonempty open interval $K\subset(-1/2,1/2)$. Choose positive irrationals $\beta_n\downarrow 0$.
By the ten martini theorem \cite{AJ2009}, each spectrum
$S_+(\beta_n)$ is a Cantor set. By the Baire category theorem there exists
$E_*\in K\setminus\bigcup_{n\ge1}S_+(\beta_n)$.
For every $n$, the cocycle $(\beta_n,M^{E_*})$ is uniformly
hyperbolic, so by openness of uniform hyperbolicity, there is an open
interval
$\beta_n\in U_n\subset(\beta_n/2,2\beta_n)$
on which there is a uniform exponential
expansion, with some rate $c_n>0$.

For $p/q\in U_n$, applying this estimate to multiples
of the period shows that the unstable eigenvalue of
$M_q^{E_*}(p/q,x)$ has modulus at least $e^{c_nq}$.
Since the determinant is one,
$\inf_{x\in\mathbb T}
    \left|\operatorname{tr}M_q^{E_*}(p/q,x)\right|
    \ge 2\cosh(c_nq)$.
Choose rationals $\alpha_n:=p_n/q_n\in U_n$, $(p_n,q_n)=1$, with denominators
sufficiently large that
$c_nq_n\ge n,\; \left(\frac{\beta_n}{2}\right)^3q_n^2\ge n$.
Then $\alpha_n\to0$, $p_n^3/q_n > \left(\frac{\beta_n}{2}\right)^3q_n^2\ge n\to\infty$, and
\[
    \inf_{x\in\mathbb T}\left|\operatorname{tr}M_{q_n}^{E_*}(\alpha_n,x)\right|
    \ge 2\cosh n\longrightarrow\infty.
\]
In particular, $E_*\in\operatorname{int}S_-(0)$ but
$E_*\notin S_+(\alpha_n)$ for every $n$.
\end{proof}
Using the dry ten martini theorem \cite{AYZ2023Dry}, one can strengthen the above example so that the period traces are unbounded along a single approximating sequence for almost every energy in an interval.

\section{Proofs of Technical Lemmas}\label{sec:ApdxA}
\begin{proof}[Proof of Lemma \ref{lem:normalform-hyper}]

Along the same lines as in \cite[Section 6.1.2]{DLYZ2023Stability}, we rewrite
\[
    \sigma A(x) = \exp \mathcal{C}^{-1} \begin{pmatrix}
        i t(x) & e^{i 2\theta(x)} \nu(x) \\
        e^{-i 2\theta(x)} \nu(x) & -i t(x)
    \end{pmatrix} \mathcal{C},
\]
with $t(x) \in \mathbb{R}$, $\nu(x) \geq 0$, and $\theta(x) \in C^r(X, \mathbb{R})$, possible since $X$ is contractible. Since $\mathrm{tr} \, \sigma A(x) > 2$, it follows that $\nu(x) > |t(x)| \geq 0$. We then solve
\begin{equation} \label{111}
    \nu(x) \sin (2(\theta(x) - \phi(x))) = -t(x).
\end{equation}
This admits a solution $\phi \in C^r(X, \mathbb{R})$ (where we again used that $X$ is contractible). We choose the branch with $\cos(2(\theta-\phi))>0$.

Let $R(x)=R_{-\phi(x)/(2\pi)}\in C^r(X, \mathrm{SO}(2,\mathbb{R}))$, we have by \eqref{111}
\[
    \begin{aligned}
                R^{-1}\sigma A(x)R&=\exp \mc{C}^{-1}\begin{pmatrix}
                \ii t &e^{\ii (2\theta-2\phi)}\nu\\
                    e^{-\ii(2\theta-2\phi)}\nu&-\ii t
                \end{pmatrix}(x)\mc{C}\\
                &=\exp \begin{pmatrix}
                    \cos(2\theta-2\phi)\nu&t-\sin(2\theta-2\phi)\nu\\
                    -t-\sin(2\theta-2\phi)\nu&-\cos(2\theta-2\phi)\nu
                \end{pmatrix}(x)=\begin{pmatrix}
                     e^{\lambda(x)} & c(x) \\ 0 & e^{-\lambda(x)} 
                \end{pmatrix}, 
            \end{aligned}
        \] 
        where $\lambda(x),c(x)\in C^r(X,\mathbb R)$.
    Let $y = \frac{-c}{2\sinh \lambda}$ and $d = (1+y^2)^{1/4}$. Define 
    \[
    B = R \begin{pmatrix} 1 & y \\ 0 & 1 \end{pmatrix} \begin{pmatrix} d & 0 \\ 0 & d^{-1} \end{pmatrix} \in C^r(X, \mathrm{SL}(2,\mathbb{R})).
    \]                
    Then $B^{-1}\sigma A B = \mathrm{diag}(e^\lambda, e^{-\lambda})$. 
    Since $\|B\| \leq \|B\|_F  \le \sqrt{2}(1+|y|)^{1/2} $ and $\max\{|c|, \sinh\lambda\}\leq \|A\|$, so $1+|y| \leq \frac{3\|A\|}{2\sinh \lambda}$, the estimate then follows.
\end{proof}

\begin{proof}[Proof of Lemma \ref{lem:normalform-elliptic}]
Following the idea of \cite{AD2008}, we construct $B$ via the fixed point of $A$ in the upper half-plane $\mathbb H=\{z:\operatorname{Im}z>0\}$. In the chart $\mathbb C(z,1)^\top$, the projective action extends to $\mathbb H$ by
\[
 z\longmapsto A\cdot z=\frac{A_{11}z+A_{12}}{A_{21}z+A_{22}},\qquad
 A\mathbb C(z,1)^\top=\mathbb C(A\cdot z,1)^\top,
\]
where $\Lambda_\theta$ corresponds to $z=\cot(\pi\theta)$ and $\Lambda_0$ to $\infty$. A point $z$ is fixed if and only if
\[
 A_{21}z^2+(A_{22}-A_{11})z-A_{12}=0.
\]
When $|\tr A|<2$, the discriminant $(\tr A)^2-4<0$, so there is a unique root $z_*\in\mathbb H$, which is simple and therefore $C^r$ in the parameters.

It remains to extend $z_*$ through $A=\pm I$, where every point is
fixed and the quadratic equation vanishes identically. Choose local coordinates $(t,x)$ near $(t_*,x_*)$
with $A(t_*,x_*)=\sigma I$, $\sigma=\pm1$, and $Q=A^\top J\partial_tA>0$.
Take a local lift with $\phi[A(t_*,x_*)](\Lambda_0)=0$ and put
$s(t,x)=\phi[A(t,x)](\Lambda_0)$. By Lemma~\ref{lem:LXZ},
$\partial_t s(t,x)<0$. The implicit function theorem then gives
an analytic graph $t=t_0(x)$, $t_0(x_*)=t_*$, for $s=0$.
On this graph, $\Lambda_0$ is fixed, hence
$A(t_0(x),x)=\sigma I$ by hypothesis. Dividing the fixed-point equation by $s(t,x)$,
\[
 \frac{A_{21}(t,x)}{s(t,x)}z^2
 +\frac{A_{22}(t,x)-A_{11}(t,x)}{s(t,x)}z
 -\frac{A_{12}(t,x)}{s(t,x)}=0.
\]
Since the numerators vanish on $t=t_0(x)$ and $\partial_t s\ne0$, the three coefficients extend analytically across $s=0$. By the definition of $s$, $A_{21}=A_{11}\tan(\pi s)$, so the leading coefficient is $\pi\sigma\ne0$ on $s=0$. If this extended quadratic has a real root $z_0=\cot(\pi\theta_0)$ at $(t_*,x_*)$, then by L'H\^opital's rule,
\[
 0=\lim_{t\to t_*}\frac{A(t,x_*)\cdot z_0-z_0}{s(t,x_*)}
 =\frac{\left.\partial_t\bigl(A(t,x_*)\cdot z_0\bigr)\right|_{t=t_*}}
 {\partial_t s(t_*,x_*)},
\]
For real $z_0=\cot(\pi\theta_0)$, this is the action on the real
Lagrangian line $\Lambda_{\theta_0}$ from Section~\ref{sec:projective-action}.
Thus $\left.\partial_t\phi[A(t,x_*)](\Lambda_{\theta_0})\right|_{t=t_*}=0$.
But Lemma~\ref{lem:LXZ} gives a strictly negative derivative since $Q>0$,
a contradiction. The quadratic therefore has two simple conjugate nonreal roots, one
in $\mathbb H$. The implicit function theorem extends this root analytically
in $(t,x)$. It agrees with $z_*$ for $s\ne0$ and is still fixed for $s=0$,
since $A=\sigma I$. The local extensions agree by uniqueness on the elliptic set.

Write $z_*=u+iv \in \mathbb H$ and set
\[
 B=\frac1{\sqrt v}\begin{pmatrix}v&u\\0&1\end{pmatrix}
 \in\mathrm{SL}(2,\mathbb R).
\]
Then $B\cdot i=z_*$, so $B^{-1}AB$ fixes $i$ and is a rotation $R_\psi$, with $B,\psi$ of the same regularity as $z_*$. Since $B$ is upper triangular with positive diagonal entries, it is homotopic to $I$, so $\psi$ has a real-valued $1$-periodic lift in the torus variables whenever $A_t$ is homotopic to the identity.

When $|\tr A|<2$, using $B^{-1}=-JB^\top J$ we have
\[
 \|B\|^2=\|BJB^{-1}\|
 =\frac{\|A-\cos(2\pi\psi)I\|}{|\sin(2\pi\psi)|}
 \leq\frac{2\|A\|}{|\sin(2\pi\psi)|}.
\]
At $A=\sigma I$, differentiating $B^{-1}AB=R_\psi$ in $t$, we have
\[
 B^\top QB=\sqrt{\det Q}\,I,\qquad
 \|B\|=\left(\frac{\lambda_{\max}(Q)}
 {\lambda_{\min}(Q)}\right)^{1/4},
\]
so $\|B\|$ is also bounded on any compact subset of $\I\times\T^d$ by continuity.
\end{proof}

\begin{proof}[Proof of Lemma \ref{perturbations-of-long-product}]
The proof follows \cite[Lemma~4.3]{ZW2012Reducibility}.
Writing $\op{Ad}(X)Y = X Y X^{-1}$ (whose operator norm is bounded by $\|X\|\|X^{-1}\|$), we rewrite the product as
\[
    M_l(I + \Delta_l) \cdots M_0(I + \Delta_0) = M^{(l+1)} \prod_{k=0}^l (I + \tilde{\Delta}_k),
\]
where $\tilde{\Delta}_k = \op{Ad}((M^{(k)})^{-1}) \Delta_k = (M^{(k)})^{-1} \Delta_k M^{(k)}$. 
Using the bound $$\|\tilde{\Delta}_k\| \leq \|(M^{(k)})^{-1}\| \|M^{(k)}\| \xi_k \leq \|M^{(k)}\|^2 \xi_k,$$ we have
\[
    \| I + \Delta^{(l)} \| = \Big\| \prod_{k=0}^l (I + \tilde{\Delta}_k) \Big\| \leq \prod_{k=0}^l (1 + \|\tilde{\Delta}_k\|) \leq \exp\Biggl( \sum_{k=0}^l \|M^{(k)}\|^2 \xi_k \Biggr).
\]
Since $\Delta^{(l)} = (I + \Delta^{(l)}) - I$, the estimate follows.
\end{proof}

\begin{proof}[Proof of Lemma \ref{1storder}]
    We prove by induction. The case $k=1$ is trivial. 
Suppressing $n$, and write $P_{j,k}=\prod_{d=j}^k(I+A_d)$, with
$P_{k+1,k}=I$, $S_l=\sum_{d=1}^l A_d$ for $l>0$ and $S_l=0$ for $l\le0$. For $k\ge2$, we employ
the following identity from telescoping
\begin{equation}\label{first-telescope}
 P_{1,k}-I-S_k
 =\sum_{l=1}^{k-1}P_{l+2,k}A_{l+1}S_l.
\end{equation}
 Fix
$L=1+\lfloor1/\omega_2\rfloor$, we let
$T_l=L^{-1}\sum_{i=1}^L S_{l-i}$. By \eqref{eq:cond},
\[
 S_l-T_l=O(\omega_1),\qquad
 T_l-T_{l-1}=\frac{S_{l-1}-S_{l-1-L}}{L}=O(\omega_1\omega_2).
\]
Now we do the induction. Assume that every shorter consecutive product has norm $O(1)$. In \eqref{first-telescope}, the cost of replacing $S_l$ by $T_l$ is
$O(k\omega_1\omega_2)$. For the contribution of $T_l$, another telescoping gives
\[
 \sum_{l=1}^{k-1}P_{l+2,k}A_{l+1}T_l
 =\sum_{l=1}^{k-1}(P_{l+1,k}-I)(T_l-T_{l-1})
 =O(k\omega_1\omega_2).
\]
Hence
we close the induction.
\end{proof}

\begin{proof}[Proof of Lemma \ref{kuzmin}]
The following proof is modified from \cite{Reyna2020}. 
    The case \( n = 1 \) is trivial. For \( n \geq 2 \) put \( b_k = \pi(a_k - a_{k-1}) \) for \( 2 \leq k \leq n \) and \( e_k = e^{2\pi i a_k} \) for \( 1 \leq k \leq n \), then
\begin{align*}
\sum_{k=1}^n e_k &= \left(e_1 + e_2 \frac{ie^{-ib_2}}{2 \sin b_2}\right) 
+ \sum_{k=2}^{n-1} \left(e_k - e_k \frac{ie^{-ib_k}}{2 \sin b_k} + e_{k+1} \frac{ie^{-ib_{k+1}}}{2 \sin b_{k+1}}\right) 
+ \left(e_n - e_n \frac{ie^{-ib_n}}{2 \sin b_n}\right) \\
&= e_1 \left(1 + \frac{ie^{ib_2}}{2 \sin b_2}\right) 
+ \sum_{k=2}^{n-1} e_k \left(1 - \frac{ie^{-ib_k}}{2 \sin b_k} + \frac{ie^{ib_{k+1}}}{2 \sin b_{k+1}}\right) 
+ e_n \left(1 - \frac{ie^{-ib_n}}{2 \sin b_n}\right) \\
&= e_1 \frac{ie^{-ib_2}}{2 \sin b_2} 
- \frac{i}{2} \sum_{k=2}^{n-1} e_k (\cot b_k - \cot b_{k+1}) 
- e_n \frac{ie^{ib_n}}{2 \sin b_n},\end{align*}
It follows
\begin{align*}
\left|\sum_{k=1}^n e_k\right| &\leq \frac{1}{2 \sin b_2} + \frac{1}{2} \sum_{k=2}^{n-1} |\cot b_k - \cot b_{k+1}| + \frac{1}{2 \sin b_n} \\
&\leq \frac{1 + |\cos b_2|}{2 \sin b_2} + \frac{1 +| \cos b_n|}{2 \sin b_n} 
< \frac{2}{\sin \pi \gamma} \leq \frac{1}{\gamma}.
\end{align*}
where the second inequality we use the monotonicity of $b_k$.
\end{proof}
\begin{proof}[Proof of Lemma \ref{lem:oscillation}]
    Without loss of generality, assume $\int_{\mathbb{T}} f(x) \, dx = 0$. Consider the Fourier series expansion $f(x) = \sum_{l \neq 0} \hat{f}_l e^{2\pi i l x}$. The sum $g(x)$ can be written as
    \[
        g(x) = \sum_{k=0}^{q-1} f\left(x + \frac{kp}{q}\right) = \sum_{l \neq 0} \hat{f}_l e^{2\pi i l x} \sum_{k=0}^{q-1} e^{2\pi i l \frac{kp}{q}}.
    \]
    Since $(p, q) = 1$, the inner sum $\sum_{k=0}^{q-1} e^{2\pi i l k\tfrac{p}{q}}$ equals $q$ if $q$ divides $l$, and vanishes otherwise. It follows that
    \[
        g(x) = q \sum_{m \neq 0} \hat{f}_{mq} e^{2\pi i mq x}.
    \]
    Given $f \in C^r(\mathbb{T},\C)$, its Fourier coefficients satisfy $\hat{f}_l = O(|l|^{-r})$(where the constant depends only on $C^r$ norm of $f$) for $l \neq 0$. Consequently, the term $g(x)$ inherits this decay, which completes the proof.
\end{proof}

\section{Several counterexamples}

\begin{example}\label{coutex-top}
For the critical almost Mathieu operator $v(x)=2\cos(2\pi x)$, one has $S_-(\alpha)=\emptyset$ for every $\alpha\in\R\setminus\Q$, whereas $S_-(\tfrac{p}{q})$ is a nonempty finite set of $q$ points for every reduced rational $\tfrac{p}{q}$ (by Chambers' formula). Consequently, $\alpha\mapsto S_-(\alpha)$ is nowhere continuous in the Hausdorff metric.
\end{example}

\begin{example}\label{coutex-LE}
For the subcritical almost Mathieu operator $v(x)=\cos(2\pi x)$, the Lyapunov exponent at $E=0$ satisfies $L(\frac{1}{2},0)>0$ (since $0\notin S_-(\frac{1}{2})$), whereas $L(\frac{m}{2m+1},0)=0$ for every $m\ge 1$ (since $0\in S_-(\frac{p}{q})$ whenever $q$ is odd, by Chambers' formula and symmetry). Note that $|\frac{m}{2m+1}-\frac{1}{2}|=\frac{1}{2(2m+1)}$, so this discontinuity persists even at the optimal rational approximation rate $O(q_m^{-1})$ in \eqref{eq:1/bq}.
\end{example}

\begin{example}\label{coutex-ae contininuity}
For the subcritical almost Mathieu operator $v(x)=\cos(2\pi x)$ and any $\alpha\in\R$ (so $|S_-(\alpha)|=2>0$), there is a sequence of rationals $\frac{p_j}{q_j}\to\alpha$ such that
\[
 \liminf_{j\to\infty} S_-(\tfrac{p_j}{q_j})=\emptyset.
\]
Thus set-theoretic convergence of $S_-$ (Section~\ref{limit definition}) does not hold for all rational sequences approaching $\alpha$, and passing to a subsequence in Corollary~\ref{Cor:set-} is necessary.
\end{example}

\begin{proof}
Let $N(\beta,E)$ denote the phase-averaged IDS.
For a fixed $n$, we cover $[-4,4]$ with gaps of $S_-(\frac{p}{q})$, where $\frac{p}{q}$ ranges over all rationals with $|\frac{p}{q}-\alpha|<1/n$. Write $I_n=(\alpha-\frac{1}{n},\alpha+\frac{1}{n})$. For $E\in[-4,4]$, choose integers $k\ge 1$ and $m$ so that $k(\alpha-\frac{1}{n})+m<0$ and $k(\alpha+\frac{1}{n})+m>1$, and put $g(\beta)=N(\beta,E)-k\beta-m$. Since $N(\cdot,E)\in[0,1]$, we have $g(\alpha-\frac{1}{n})>0>g(\alpha+\frac{1}{n})$; setting
\[
 \beta_1=\sup\{\beta\in I_n:g(\beta)>0\},\qquad
 \beta_2=\inf\bigl\{\beta\in(\beta_1,\alpha+\tfrac{1}{n}):g(\beta)<0\bigr\},
\]
continuity of $N(\cdot,E)$ implies that $\beta_1\le\beta_2$, $[\beta_1,\beta_2]\subset I_n$, and $g=0$ on $[\beta_1,\beta_2]$.

We claim that $[\beta_1,\beta_2]$ contains a rational $\beta^*$. This is immediate when $\beta_1<\beta_2$. Suppose instead that $\beta_1=\beta_2=\beta_0$ is irrational, so $N(\beta_0,E)=k\beta_0+m\in(0,1)$. By the dry ten martini theorem for subcritical AMO \cite{AYZ2023Dry}, the $k$-th gap $[E_-,E_+]$ at $\beta_0$ is open ($E_-<E_+$). Choosing $E'\in(E_-,E_+)$, openness of the gap and stability of gap labeling ensure that $N(\beta,E')=k\beta+m$ on a neighborhood $J$ of $\beta_0$. By monotonicity of $N(\beta,\cdot)$, we then have $g\ge 0$ on $J$ if $E\ge E'$ (contradicting $\beta_2=\beta_0$) and $g\le 0$ on $J$ if $E\le E'$ (contradicting $\beta_1=\beta_0$).

Take a rational $\beta^*=\frac{p}{q}\in[\beta_1,\beta_2]$ with $(p,q)=1$. Then $N(\frac{p}{q},E)=k\frac{p}{q}+m\in\frac{1}{q}\Z$. Thus $E\in S_-(\beta^*)^c$ by Chambers' formula (see \cite{AD2008}): for any $E'\in S_-(\frac{p}{q})$, we have $|\tr M_q^{E'}(\frac{p}{q},x)|<2$ for a.e.\ $x\in\T$ inside the same $j$-th band, so $\frac{j-1}{q}<N(\frac{p}{q},E')<\frac{j}{q}$. For such $E$, we choose the gap of $S_-(\beta^*)$ that contains $E$ as an element of the open cover.

For each $n$, take a finite subcover with corresponding $\frac{p_{i,n}}{q_{i,n}}$. Therefore along this sequence of rationals, for every $E\in[-4,4]$, $E\in S_-(\frac{p_{i,n}}{q_{i,n}})^c$ for infinitely many $\frac{p_{i,n}}{q_{i,n}}$. Since $S_-(\frac{p_{i,n}}{q_{i,n}})\subset[-4,4]$, we conclude that $\liminf S_-(\frac{p_{i,n}}{q_{i,n}})=\emptyset\neq S_-(\alpha)$.
\end{proof}

\newcommand{\noop}[1]{}

\end{document}